\documentclass[10pt]{amsart}
\usepackage{mathtools,amssymb}
\usepackage{array,booktabs}
\usepackage[margin=1in]{geometry}
\usepackage{cite}
\usepackage{enumitem}
\setlist[enumerate]{itemsep=1pt,topsep=3pt,parsep=0pt,leftmargin=*}
\usepackage{hyperref}
\hypersetup{
    hidelinks,
    hypertexnames=false,
    pdftitle={Semidefinite programming is almost always polynomial time},
    pdfauthor={Tianyun Tang and Lek-Heng Lim}
}

\newcommand{\R}{\mathbb R}
\newcommand{\Z}{\mathbb Z}
\newcommand{\A}{\mathcal A}
\DeclareMathOperator{\dist}{dist}
\DeclareMathOperator{\coef}{coef}
\DeclareMathOperator{\diag}{diag}
\DeclareMathOperator{\tr}{tr}
\DeclareMathOperator{\poly}{poly}
\newtheorem{theorem}{Theorem}
\newtheorem{lemma}[theorem]{Lemma}
\newtheorem{proposition}[theorem]{Proposition}

\theoremstyle{definition}
\newtheorem*{question}{Question}
\theoremstyle{remark}

\title{Semidefinite programming is almost always polynomial time}
\author[T.~Tang]{Tianyun Tang}
\address{Computational and Applied Mathematics Initiative, Department of Statistics,
University of Chicago, Chicago, IL 60637}
\email{tianyuntang@uchicago.edu}
\author[L.-H.~Lim]{Lek-Heng~Lim}
\address{Computational and Applied Mathematics Initiative, Department of Statistics,
University of Chicago, Chicago, IL 60637}
\email{lekheng@uchicago.edu}

\begin{document}

\begin{abstract}
Semidefinite feasibility asks whether an affine space of real symmetric
matrices contains a positive semidefinite matrix. For rational data,
it remains open whether this problem belongs to NP in the Turing model.
With AI assistance, we give a deterministic algorithm for deciding
primal and dual semidefinite feasibility exactly. Under partial bit
randomization, its running time is polynomial both in expectation
and with high probability. For $m$ symmetric integer constraint matrices
of order $n$ with $m<n(n+1)/2$, it suffices to randomize $O(\log n)$
low bits per independent entry. The result also holds for arbitrary rational
input matrices under additive perturbations on finite grids.
The algorithm approximates a scalar whose sign determines feasibility
whenever it is nonzero. If the approximation cannot certify the sign,
the algorithm invokes an exact algebraic test. We bound the probability
of invoking this test, including the case in which the scalar vanishes.
We have formally verified the full theorem in Lean~4.
\end{abstract}


\maketitle

\section{Introduction}

Let $A_0,\ldots,A_m$ be rational symmetric matrices of order $n\ge2$ and
$b\in\mathbb Q^m$, $m\ge1$. We consider the two semidefinite feasibility problems
\begin{align}
 &\exists X\succeq0\quad \langle A_i,X\rangle=b_i\quad(1\le i\le m),
   \tag{P}\label{eq:P}\\
 &\exists x\in\R^m\quad A_0+\sum_{i=1}^m x_iA_i\succeq0 .
   \tag{D}\label{eq:D}
\end{align}
Here $\langle A,X\rangle:=\tr(AX)$. We decide primal and dual feasibility
separately. Both can hold for the same data. We assume $m<d$,
where $d:=n(n+1)/2$ is the dimension of the space $\mathbb S^n$ of
real symmetric matrices of order $n$.

For fixed $m$, Porkolab and Khachiyan~\cite{pk} gave a polynomial-time
algorithm for \eqref{eq:P} in 1997, and real quantifier elimination yields
one for \eqref{eq:D}~\cite{basu}. When both $m$ and $n$ vary, it remains
open whether exact SDP feasibility with rational data belongs to NP in the
Turing model~\cite[Section~2.3]{lr}. Ramana~\cite{ramana} proved that
the problem belongs to NP if and only if it belongs to coNP. Thus, under
the widely held assumption $\mathrm{NP}\ne\mathrm{coNP}$, SDP feasibility
is neither NP-complete nor coNP-complete.

\subsubsection*{Smoothed analysis.}
Worst-case analysis can be dominated by a few pathological inputs.
A popular approach to addressing this limitation is \emph{smoothed
analysis}. It averages the running time of an algorithm over random
perturbations of each input and then takes the worst case over all
original inputs of a given size.
The simplex method can take exponentially many steps in the
worst case~\cite{km}. Spielman and Teng~\cite{simplex} showed that under Gaussian
perturbations the expected number of steps of their simplex algorithm
is polynomial in the input dimensions and the reciprocal of the
noise level.
Dunagan, Spielman
and Teng~\cite{dst} studied how such perturbations affect the distance
to ill-posedness in linear programming. 

Smoothed analysis has also been used in SDP feasibility. For homogeneous SDP feasibility with Gaussian data,
Amelunxen and B{\"u}rgisser~\cite[Corollary~1.3]{ab} bounded the
expected number of interior-point iterations.
Cifuentes and Moitra~\cite[Theorem~2]{cm} established polynomial
iteration bounds for approximately solving a least-squares formulation
of \eqref{eq:P} under continuous perturbations of the constraint
matrices, assuming compact sublevel sets. However, neither of these two results bounds the
bit complexity of deciding SDP feasibility exactly in the Turing model. Therefore, it is natural to ask the following question:

\begin{question}
Do random perturbations allow us to decide each of \eqref{eq:P} and
\eqref{eq:D} \emph{exactly} in expected polynomial time in the Turing model?
\end{question}

We answer this question affirmatively for perturbations on finite
rational grids. In fact, we prove more: for every choice of the fixed
data, the algorithm runs in polynomial time for all but an
$n^{-\Omega(m)}$ fraction of the perturbations. This is the sense in
which we use \emph{almost always} in the title.

The main idea is to show that polynomially many bits of precision
almost always suffice. For each problem, we approximate a number whose
sign determines feasibility whenever it is nonzero. In the worst case,
certifying its sign can require exponentially many bits of precision.
We use only polynomially many bits and invoke an exact algebraic test
if the sign remains uncertain. We show that this happens so rarely
that the expected running time is polynomial despite the exponential
worst-case bound of the exact test.

\subsubsection*{Model and result.}
Since continuous perturbations almost surely admit no finite binary
encoding and rounding can change feasibility,
we consider discrete perturbations. A classical example is
\emph{partial bit randomization}, studied by Banderier, Beier and
Mehlhorn~\cite{bbm} for shortest paths and described
in \cite[Definition~1.4]{st}. In the uniform version used here,
we replace the lowest $\ell$ bits of each integer coefficient by
independent fair bits while keeping the remaining bits unchanged. For example,
\[
  (101)_{10}=(1100\,101)_2
  \xrightarrow{\ \ell=3\ }
  (1100\,{\ast}{\ast}{\ast})_2
  \sim\operatorname{Unif}\{96,\ldots,103\},
\]
where each $\ast$ denotes an independent fair bit.

Fix rational symmetric matrices $\bar A_1,\ldots,\bar A_m$ and keep
$b$ and $A_0$ fixed. Let $U_1,\ldots,U_m$ be symmetric random matrices.
We sample all their upper triangular entries independently and set
\begin{equation}\label{eq:grid}
 A_i:=\bar A_i+U_i,\qquad
 (U_i)_{jk}\sim\operatorname{Unif}\{0,\ldots,2^\ell-1\},
 \quad 1\le i\le m,\quad 1\le j\le k\le n .
\end{equation}
The matrices $\bar A_i$ in \eqref{eq:grid} may be arbitrary rational
symmetric matrices. If every $(\bar A_i)_{jk}\in 2^\ell\Z$, then
\eqref{eq:grid} gives classical partial bit randomization.
For grids with a common positive rational spacing, factor out the
spacing and absorb it into $X$ in \eqref{eq:P} or $x$ in \eqref{eq:D}.
This reduces the problem to \eqref{eq:grid} with at most a polynomial
change in the input length.

Let $\operatorname{size}(\cdot)$ denote the binary encoding length
of its arguments, with matrices stored in dense format. Define
\begin{equation}\label{eq:encoding}
 N :=
 \underbrace{\operatorname{size}(n,m,A_0,b,\bar A_1,\ldots,\bar A_m)}
            _{\text{fixed data}}
 +
 \underbrace{\frac{mn(n+1)}{2}\ell}_{\text{random bits}}.
\end{equation}

\begin{theorem}\label{thm:main}
There exist deterministic algorithms for \eqref{eq:P} and
\eqref{eq:D}, absolute constants $c,C>0$ and a polynomial $p$ such that
whenever $1\le m<d$ and $\ell\ge C\log_2 n$, each algorithm gives the
correct answer for every realization of \eqref{eq:grid} and its
running time $\tau$, measured in bit operations, satisfies
\[
 \mathbb E[\tau]\le p(N),\qquad
 \Pr\{\tau>p(N)\}\le 2^{-c\ell m}\le n^{-cCm},
\]
where $N$ is defined in \eqref{eq:encoding}.
\end{theorem}

Theorem~\ref{thm:main} shows that under \eqref{eq:grid} we can
\emph{almost always} decide SDP feasibility exactly in polynomial time
without any compactness assumption. For both \eqref{eq:P} and \eqref{eq:D},
the probability of exceeding $p(N)$ bit operations is exponentially small
in $\ell m$, uniformly over all fixed data. Sections~\ref{sec:algorithm}--\ref{sec:y} prove Theorem~\ref{thm:main}
for \eqref{eq:P}. Appendix~\ref{sec:dual} gives the modifications for
\eqref{eq:D}. The Lean~4 proof covers Theorem~\ref{thm:main}
in full.\footnote{See
\href{https://github.com/TTYmath/SDPFeasibility_Lean/blob/main/SmoothedSDP/PaperTheorem.lean}{\texttt{SmoothedSDP.theorem1\_paper\_with\_tail}}
in \url{https://github.com/TTYmath/SDPFeasibility_Lean}.}

\section{Algorithmic framework}\label{sec:algorithm}

If $b=0$, then $X=0$ solves \eqref{eq:P}. Otherwise we first try to
decide feasibility by the sign of a single number $f_{\rm P}$. We use
an exact algebraic test when the sign cannot be certified.

\subsection{Testing primal feasibility}\label{sec:sign}

For a symmetric matrix $Y$ of order $n$ and $x\in\R^m$, define the
linear constraint map and its adjoint by
\begin{equation}\label{eq:pencil}
 \A(Y):=(\langle A_i,Y\rangle)_{i=1}^m,\qquad
 \A^*(x):=\sum_{i=1}^m x_iA_i .
\end{equation}
Thus $x^\top\A(Y)=\langle\A^*(x),Y\rangle$.
Following Freund and Vera~\cite[eqs.~(19) and~(31)]{fv}, define
\begin{equation}\label{eq:fP}
 f_{\rm P}:=\max_{\|x\|_\infty=1}
       \min\{\lambda_{\min}(\A^*(x)),-b^\top x\}.
\end{equation}

\subsubsection*{The sign of $f_{\rm P}$.}
If $f_{\rm P}>0$, then \eqref{eq:P} is infeasible. Indeed, a maximizer
$x$ in \eqref{eq:fP} satisfies $\A^*(x)\succ0$ and $b^\top x<0$.
Any feasible $X$ would therefore give the contradiction
\[
 0\le\langle \A^*(x),X\rangle=x^\top\A(X)=b^\top x<0.
\]

If $f_{\rm P}<0$, then \eqref{eq:P} is feasible. Otherwise $b$ lies
outside the convex cone $\mathcal C:=\{\A(X):X\succeq0\}$.
Weak separation gives a nonzero $x$ with $x^\top b\le x^\top y$
for every $y\in\mathcal C$. Since $\mathcal C$ is a cone containing
zero, $x^\top b\le0$ and $x^\top y\ge0$ on $\mathcal C$. In particular,
$z^\top\A^*(x)z=x^\top\A(zz^\top)\ge0$ for every $z\in\R^n$ by
\eqref{eq:pencil}. Thus $\A^*(x)\succeq0$. Normalizing $x$ in
\eqref{eq:fP} yields $f_{\rm P}\ge0$, a contradiction. This argument
does not require $\mathcal C$ to be closed.

\subsubsection*{When to use the exact test.}
Maximizing in \eqref{eq:fP} over the $2m$ faces $x_i=\pm1$ of
$[-1,1]^m$ gives $2m$ bounded SDPs
(see also~\cite[Remarks~6 and~7]{fv}).
For $\epsilon>0$, approximate their optima as in
\eqref{eq:face-sdps} to obtain $|\hat f_{\rm P}-f_{\rm P}|\le\epsilon/2$.

If $|\hat f_{\rm P}|>\epsilon/2$, then $\hat f_{\rm P}$ has the sign
of $f_{\rm P}$. Otherwise, invoke the exact algebraic test. In this case
\begin{equation}\label{eq:switch}
 |\hat f_{\rm P}|\le\epsilon/2
 \quad\Longrightarrow\quad
 |f_{\rm P}|\le|\hat f_{\rm P}|+|\hat f_{\rm P}-f_{\rm P}|\le\epsilon .
\end{equation}

\subsection{Expected cost of deciding primal feasibility}

Proposition~\ref{prop:smallf} bounds the probability of
$|f_{\rm P}|\le\epsilon$ in \eqref{eq:switch}. Lemma~\ref{lem:algorithm}
bounds the costs of the two tests. For $N$ in \eqref{eq:encoding}, set
\begin{equation}\label{eq:precision}
 W:=2^\ell,\qquad R:=2^{(N+2)^{100}},\qquad T:=n^{160},\qquad
 \epsilon:=R^{-100T}.
\end{equation}

\begin{proposition}\label{prop:smallf}
There exist absolute constants $c,C_0>0$ and $m_0$ such that
for $b\ne0$, $m_0\le m<d$ and $W\ge n^{C_0}$,
\begin{equation}\label{eq:smallP}
 \Pr\{|f_{\rm P}|\le\epsilon\}\le W^{-cm}.
\end{equation}
\end{proposition}

\begin{lemma}\label{lem:algorithm}
Let $T_{\rm sign}$ and $T_{\rm exact}$ denote the worst-case bit costs
of approximating $f_{\rm P}$ within $\epsilon/2$ and deciding
\eqref{eq:P} by the exact algebraic test, respectively.
For $\epsilon$ in \eqref{eq:precision} and some absolute constant $K$,
\begin{equation}\label{eq:exact-time}
 T_{\rm sign}\le\poly(N),\qquad T_{\rm exact}\le(2n)^{Km}\poly(N).
\end{equation}
\end{lemma}

\begin{proof}[Proof of Theorem~\ref{thm:main} for \eqref{eq:P}]
Take $C_0,m_0$ from Proposition~\ref{prop:smallf} and $K$ from
Lemma~\ref{lem:algorithm}. Choose $0<c\le 1/2$ so that
\eqref{eq:smallP} holds with exponent $2c$, and take
$C\ge\max\{C_0,2K/c,1/c\}$.
If $b=0$, the preliminary check suffices.
If $m<m_0$, use the exact test alone. By \eqref{eq:exact-time}, its
cost is polynomial since $(2n)^{Km}\le(2N)^{Km_0}$.

Suppose $m_0\le m<d$ and $b\ne0$.
Since $\ell\ge C\log_2 n$, we have $W=2^\ell\ge n^C\ge n^{C_0}$.
By \eqref{eq:switch} and \eqref{eq:smallP}, the probability of
invoking the exact test is at most $W^{-2cm}$ when $N$ is known.
When only the perturbed data are given, Appendix~\ref{sec:tests}
bounds this probability by $2W^{-2cm}$. Since $W^{cm}\ge n^{cCm}\ge2$,
\[
 \Pr\{\text{exact test is invoked}\}
 \le 2W^{-2cm}\le W^{-cm}=2^{-c\ell m}\le n^{-cCm}.
\]
By \eqref{eq:exact-time}, the algorithm takes only polynomial time
unless it invokes the exact test. The same probability bound gives
\begin{equation}\label{eq:expected-work}
 \begin{aligned}
 \mathbb E[\tau]
 &\le\poly(N)+W^{-cm}T_{\rm exact}\\
 &\le\poly(N)\bigl(1+W^{-cm}(2n)^{Km}\bigr)\\
 &\le\poly(N)\bigl(1+n^{(2K-cC)m}\bigr).
 \end{aligned}
\end{equation}
The last inequality uses $2n\le n^2$ and $W\ge n^C$.
Since $2K-cC\le0$, one polynomial $p(N)$ bounds the expected cost,
the cost for $m<m_0$ and the cost of the preliminary and sign tests.
Thus $\tau>p(N)$ implies that $m\ge m_0$ and the algorithm invoked
the exact test.
\end{proof}

\section{Why \texorpdfstring{$|f_{\rm P}|$}{the absolute primal value} is unlikely to be small}\label{sec:arithmetic}

Call $U:=(U_1,\ldots,U_m)$ \emph{exceptional} if $|f_{\rm P}|\le\epsilon$.
All $W^{md}$ inputs in \eqref{eq:grid} are equally likely, so
Proposition~\ref{prop:smallf} reduces to proving
\begin{equation}\label{eq:count-goal}
 \#\{U:|f_{\rm P}|\le\epsilon\}\le W^{md-cm}.
\end{equation}
Assume $b\ne0$, $m_0\le m<d$ and $W\ge n^{C_0}$ for sufficiently large
$m_0,C_0$. Recall $\epsilon=R^{-100T}$ from \eqref{eq:precision}.
Write $\A_U$ for the map in \eqref{eq:pencil} under perturbation $U$.
Unsubscripted norms are Euclidean for vectors and Frobenius for matrices.
The next lemma gives necessary conditions for $U$ to be exceptional.

\begin{lemma}\label{lem:contact}
For each exceptional $U$, there exist $x,u,Y,Z$ satisfying
\begin{equation}\label{eq:contact}
 \begin{gathered}
 \|x\|_\infty=1,\quad 0\le u\le R^{1/100},\quad
 Y,Z\succeq0,\quad \max_iY_{ii}=1,\\
 \|Z-\A_U^*(x)\|+\|\A_U(Y)-ub\|+\|ZY\|\le R^{-20T}.
 \end{gathered}
\end{equation}
These choices can be made simultaneously so that for every ordered
pair of exceptional inputs $U,U'$,
\begin{equation}\label{eq:cross}
 (x')^\top(\A_U-\A_{U'})(Y)\le R^{-10T},
\end{equation}
where $x'$ comes from $U'$ and $Y$ from $U$.
\end{lemma}

The proof of Lemma~\ref{lem:contact} is in Appendix~\ref{sec:contact}.
The entries of $x,Y,Z$ in \eqref{eq:contact} need not be rational.
To count exceptional inputs, we study how closely rational subspaces
approximate $x$ and $Y$ in \eqref{eq:cross}.

\subsection{Rational approximation}\label{sec:height}

A subspace of $\R^p$ or $\mathbb S^n$ is \emph{rational} if it has a
basis with rational entries. Its elements need not have rational entries.
For a rational subspace $E\subseteq\R^p$ of dimension $e$, the lattice
$E\cap\Z^p$ has rank $e$.
Choose $Q\in\Z^{p\times e}$ whose columns form a basis of this lattice
over $\Z$. Following~\cite[Theorem~1]{schmidt}, we define the \emph{height}
of $E$ by
\begin{subequations}
\begin{equation}\label{eq:lattice-height}
 E\cap\Z^p=Q\Z^e,\qquad
 \det E:=\sqrt{\det(Q^\top Q)},\qquad \det\{0\}:=1.
\end{equation}
In $\langle U_i,Y\rangle=\tr(U_iY)$, the coefficient of $(U_i)_{jk}$ for
$j<k$ is $2Y_{jk}$. This leads to the following lattice and inner product
for computing heights and distances in $\mathbb S^n$.
\begin{equation}\label{eq:matrix-lattice}
 \begin{gathered}
 \mathcal L:=\{Y\in\mathbb S^n:Y_{jj}\in\Z\ (1\le j\le n),\
                                  2Y_{jk}\in\Z\ (j<k)\},\\
 \langle X,Y\rangle_{\rm c}:=\sum_jX_{jj}Y_{jj}+\sum_{j<k}(2X_{jk})(2Y_{jk}).
 \end{gathered}
\end{equation}
For a rational subspace $E\subseteq\mathbb S^n$ of dimension $e$, let
$Q_1,\ldots,Q_e$ be a basis of $E\cap\mathcal L$ over $\Z$. Define
\begin{equation}\label{eq:coefficients}
 \det E:=\sqrt{\det[\langle Q_i,Q_j\rangle_{\rm c}]_{i,j=1}^e},
 \qquad \dist_{\rm c}(Y,E):=\min_{M\in E}\|Y-M\|_{\rm c}.
\end{equation}
The induced norm satisfies $\|Y\|\le\|Y\|_{\rm c}\le\sqrt2\|Y\|$.
Both heights are independent of the lattice basis, since a change of
basis has determinant $\pm1$.
\end{subequations}

For integers $1\le s\le T$, define the two approximation costs
\begin{subequations}\label{eq:profile}
\begin{align}
 F_x(s)&:=\min_{\substack{E\subseteq\R^m\\\dist(x,E)\le R^{-s}}}
      \bigl(\log_W\det E+0.03\dim E\bigr),\label{eq:profile-x}\\
 F_Y(s)&:=\min_{\substack{E\subseteq\mathbb S^n\\\dist_{\rm c}(Y,E)\le R^{-s}}}
      \bigl(\log_W\det E+0.03\dim E\bigr),\label{eq:profile-Y}
\end{align}
\end{subequations}
where both minima range over rational subspaces $E$.
Both Gram matrices in \eqref{eq:lattice-height} and \eqref{eq:coefficients}
have integer entries. Thus $(\det E)^2$ is a positive integer, and the
minima exist since $\dim E$ takes only finitely many values.
Both costs are nondecreasing in $s$ because the admissible sets shrink.

By \eqref{eq:contact}, $|Y_{jk}|^2\le Y_{jj}Y_{kk}\le1$.
Thus $\{0\}$ is inadmissible, while the full space has height one.
By \eqref{eq:coefficients} and \eqref{eq:profile},
\begin{equation}\label{eq:profile-range}
 \begin{aligned}
  1\le\|x\|&\le\sqrt m, & 0.03\le F_x(s)&\le 0.03m,\\
  1\le\|Y\|_{\rm c}&\le2n, & 0.03\le F_Y(s)&\le 0.03d.
 \end{aligned}
\end{equation}

\subsection{Proof of Proposition~\ref{prop:smallf}}\label{sec:threecases}

If both costs are large at $T$, we count integer translates using
\eqref{eq:cross}. Otherwise we use \eqref{eq:contact} to count inputs
for each subspace approximating $x$ or $Y$.

\begin{lemma}\label{lem:cases}
Fix $0<\xi\le10^{-3}$ and take $C_0$ sufficiently large depending on $\xi$.
Choose $x,u,Y,Z$ simultaneously for all exceptional inputs as in
Lemma~\ref{lem:contact}. For each such input, take the smallest $A$ satisfying
\begin{subequations}
\begin{equation}\label{eq:choice}
 F(s):=\min\{F_x(s),F_Y(s)\},\qquad
 A\in\arg\min_{s\in\{1,\ldots,T\}}
        \frac{F(s)^8\,n^{F(s)/(\xi m)}}{s}.
\end{equation}
When $F(T)<\xi m$, choose $E$ attaining the minimum in
\eqref{eq:profile-x} at $A$ in Case~2 or in \eqref{eq:profile-Y} at $A$ in Case~3.
Resolve ties between subspaces by a fixed order. Set
\begin{equation}\label{eq:low-cost}
 e:=\dim E,\qquad D:=\det E,\qquad
 \beta:=F(A)=\log_W D+0.03e\le F(T)<\xi m.
\end{equation}
\end{subequations}
The following bounds hold for the probability of exceptional inputs.
In Cases~2 and~3, fix $(A,e,\beta)$ and sum over all $E$.
All implicit constants are absolute.
\[
 \begin{array}{clll}
 \toprule
 \text{Case}&\text{Condition}&\text{Probability at most}&\text{Proof}\\
 \midrule
 1 & F(T)\ge\xi m & W^{-\xi m/2}
                  &\text{Section~\ref{sec:shift}}\\
 2 & F(T)<\xi m,\quad F_x(A)\le F_Y(A) & n^{O(em)}W^{-0.03em+O(e\beta)}
                  &\text{Section~\ref{sec:x}}\\
 3 & F(T)<\xi m,\quad F_Y(A)<F_x(A) & n^{O(em)}W^{-0.03em+O(\xi em)}
                  &\text{Section~\ref{sec:y}}\\
 \bottomrule
 \end{array}
\]
\end{lemma}

\begin{proof}[Proof of Proposition~\ref{prop:smallf} from Lemma~\ref{lem:cases}]
In Cases~2 and~3, \eqref{eq:profile} and \eqref{eq:profile-range} give $1\le e\le d$.
Also $1\le A\le T$ by \eqref{eq:choice}.
Hence there are at most $Td\le n^{162}$ pairs $(A,e)$ by \eqref{eq:precision}.
For fixed $e$, \eqref{eq:lattice-height}, \eqref{eq:coefficients} and
\eqref{eq:low-cost} give
\[
 D^2=(\det E)^2=W^{2(\beta-0.03e)}\in\Z_{>0},\qquad
 D^2<W^{2\xi m},\qquad \beta=0.03e+\tfrac12\log_W D^2.
\]
Thus there are at most $W^{2\xi m}$ values of $\beta$.
Since $0.03e\le\beta<\xi m$ and $\xi<0.03$, we have $1\le e<m$.
Thus $2\xi m\le2\xi em$ and $e\beta<\xi em$. Summing the bounds in
Lemma~\ref{lem:cases} over $(A,e,\beta)$ in Cases~2 and~3 gives
\begin{equation}\label{eq:case-sum}
 \Pr\{|f_{\rm P}|\le\epsilon\}\le
 \underbrace{W^{-\xi m/2}}_{\text{Case 1}}
 +\underbrace{n^{O(1)}\max_{1\le e<m}n^{O(em)}W^{-0.03em+O(\xi em)}}_{\text{Cases 2 and 3}}.
\end{equation}
Choose $\xi$ so that $O(\xi em)\le 0.03em/2$. Recall that $W\ge n^{C_0}$.
Since $em\ge1$, for some absolute constant $C_1>0$ we have
\[
 n^{O(1)}n^{O(em)}\le n^{C_1em}
 \le W^{C_1em/C_0}\le W^{0.03em/4},
\]
where the last inequality holds once we take $C_0\ge4C_1/0.03$.
In \eqref{eq:case-sum}, Cases~2 and~3 contribute
at most $\max_{1\le e<m}W^{-0.03em/4}=W^{-0.03m/4}$. Adding the first bound gives
\[
 \Pr\{|f_{\rm P}|\le\epsilon\}
 \le W^{-\xi m/2}+W^{-0.03m/4}
 \le 2W^{-\xi m/2}
 \le W^{-\xi m/4},
\]
since $\xi\le10^{-3}<0.03/2$ and $m\ge m_0\ge4/\xi$ with $W\ge2$.
This proves \eqref{eq:count-goal} with $c:=\xi/4$.
\end{proof}

\section{Case 1. Counting by integer translations}\label{sec:shift}

Let $\mathcal U$ be the set of exceptional inputs with
$\min\{F_x(T),F_Y(T)\}\ge\xi m$ in Lemma~\ref{lem:cases}.
We construct the shifts for one step in Section~\ref{sec:shift-construct},
recover their indices in Section~\ref{sec:tr-distinct} and count the
translated inputs in Section~\ref{sec:tr-count}.

\subsection{Constructing the integer shifts}\label{sec:shift-construct}

For a tuple $D:=(D_1,\ldots,D_m)$ of symmetric integer matrices, define
\begin{equation}\label{eq:shift-map}
 \mathcal D(Y):=(\langle D_i,Y\rangle)_{i=1}^m,\qquad
 \mathcal D^*(x):=\sum_{i=1}^m x_iD_i,\qquad
 \|D\|^2:=\sum_{i=1}^m\|D_i\|^2 .
\end{equation}
If $U+D=U'+D'$, then $\A_U-\A_{U'}=\mathcal D'-\mathcal D$
by \eqref{eq:pencil}. Applying \eqref{eq:cross} in both orders gives
\begin{equation}\label{eq:tr-collision}
 U,U'\in\mathcal U,\quad U+D=U'+D'\quad\Longrightarrow\quad
 \begin{cases}
 (x')^\top(\mathcal D-\mathcal D')(Y)\ge -R^{-10T},\\
 x^\top(\mathcal D-\mathcal D')(Y')\le R^{-10T}.
 \end{cases}
\end{equation}

\subsubsection*{One translation step.}
From a nonempty set $\mathcal T\subseteq\mathcal U$ we will select
disjoint groups $\mathcal T_j$ and construct $M$ shifts for each group.
Fix rational subspaces $E_x\subseteq\R^m$ and $E_Y\subseteq\mathbb S^n$
of cost at most $s<\xi m$. Recall from \eqref{eq:profile} that $E$ has
cost $\log_W\det E+0.03\dim E$.
Let $\Pi_x,\Pi_Y$ project onto their orthogonal complements, using
$\langle\cdot,\cdot\rangle_{\rm c}$ from \eqref{eq:matrix-lattice} on
$\mathbb S^n$. By Case~1 and \eqref{eq:profile}, for every $U\in\mathcal T$,
\begin{equation}\label{eq:tr-distances}
 \|\Pi_x x\|=\dist(x,E_x)>R^{-T},\qquad
 \|\Pi_Y Y\|_{\rm c}=\dist_{\rm c}(Y,E_Y)>R^{-T}.
\end{equation}

\begin{lemma}[Shifts and projections]\label{lem:translation}
Call $D$ in \eqref{eq:shift-map} a \emph{shift for $(E_x,E_Y)$} if
\begin{equation}\label{eq:shift-def}
 E_x\subseteq\ker\mathcal D^*,\qquad E_Y\subseteq\ker\mathcal D .
\end{equation}
For every such shift and all $p\in\R^m$, $Q\in\mathbb S^n$,
\begin{equation}\label{eq:shift-project}
 p^\top\mathcal D(Q)=(\Pi_x p)^\top\mathcal D(\Pi_Y Q),\qquad
 |p^\top\mathcal D(Q)|\le\|D\|\,\|\Pi_x p\|\,\|\Pi_Y Q\|_{\rm c}.
\end{equation}
\end{lemma}
\begin{proof}
By \eqref{eq:shift-def}, $\mathcal D^*(p-\Pi_xp)=0$ and
$\mathcal D(Q-\Pi_Y Q)=0$. Now use Cauchy--Schwarz in \eqref{eq:shift-map}
and $\|\Pi_Y Q\|\le\|\Pi_Y Q\|_{\rm c}$.
\end{proof}

\subsubsection*{Choosing directions.}
Replace each subspace by a rational superspace of minimum cost,
retaining the notation for the subspaces and projections.
The minima exist as in \eqref{eq:profile}. This preserves the cost bound
and can only restrict the shifts in \eqref{eq:shift-def}.

Put $H:=W^{1/100}$. We take $C_0$ large enough that the fixed polynomial
factors in $n$ below are $o(H)$. Appendix~\ref{sec:tr-directions}
constructs lists of at most $2m$ vectors $e\in\Z^m\cap E_x^\perp$
and $2d$ matrices $F\in\mathcal L\cap E_Y^{\perp_{\rm c}}$.
For each input choose a pair from these lists satisfying
\begin{equation}\label{eq:tr-pivots}
 \|e\|,\|F\|_{\rm c}\le\poly(n)H^3,\qquad
 e^\top x\ge\|\Pi_x x\|,\qquad
 \langle F,Y\rangle_{\rm c}\ge\|\Pi_Y Y\|_{\rm c}.
\end{equation}
By \eqref{eq:tr-distances} and \eqref{eq:tr-pivots}, we can normalize the projections by
\begin{equation}\label{eq:tr-projections}
 a:=\frac{\Pi_x x}{e^\top x},\qquad
 B:=\frac{\Pi_Y Y}{\langle F,Y\rangle_{\rm c}},\qquad
 e^\top a=\langle F,B\rangle_{\rm c}=1,\qquad
 \|a\|,\|B\|_{\rm c}\le1 .
\end{equation}

\subsubsection*{Grouping the inputs.}
For each input take the least positive integer $q$ for which
\begin{equation}\label{eq:tr-hit}
 \min\{\dist(qa,\Pi_x\Z^m),\ \dist_{\rm c}(qB,\Pi_Y\mathcal L)\}\le H^{-25}.
\end{equation}
To see that $q$ exists, partition $[0,1)^m$ into
$\lceil\sqrt m H^{25}\rceil^m$ equal cubes. Among the fractional parts of $ia$ for
$0\le i\le\lceil\sqrt m H^{25}\rceil^m$, two lie in the same cube.
Subtract and apply $\Pi_x$. Since $\Pi_xa=a$, this gives
$q\le\lceil\sqrt m H^{25}\rceil^m\le H^{26m}$.

\begin{lemma}[Choosing a class]\label{lem:tr-group}
Partition $\mathcal T$ by $e,F,q$ and which distance in
\eqref{eq:tr-hit} is at most $H^{-25}$. Use the first in case both qualify.
For each class set
\begin{equation}\label{eq:tr-parameters}
 M:=\lceil H^{18}q^2\rceil,\qquad w:=\log_W q+0.18 .
\end{equation}
Then some class $\mathcal T_*$ satisfies
\begin{equation}\label{eq:tr-group}
 M|\mathcal T_*|\ge4W^{w/2}|\mathcal T|.
\end{equation}
\end{lemma}
\begin{proof}
There are at most $8md$ classes for each $q$. Thus
\[
 \sum_{\rm classes}\frac{W^{w/2}}{M}
 \le 8md\sum_{q\ge1}\frac{H^9\sqrt q}{H^{18}q^2}\le\frac15.
\]
If every class failed \eqref{eq:tr-group}, summing their sizes would
give $|\mathcal T|<4|\mathcal T|/5$.
\end{proof}

\subsubsection*{Choosing the centers.}
Fix $\mathcal T_*$ from Lemma~\ref{lem:tr-group}.
All inputs in this class have the same $e,F,q$ and choice of distance. Put
\begin{equation}\label{eq:tr-grid}
 r:=H^{-25}/q,\qquad k:=H^{-14}/q,\qquad r=H^{-11}k .
\end{equation}
Suppose the first distance in \eqref{eq:tr-hit} was chosen.
For each $a$, choose the center $c$ so that $qc$ is a nearest point
to $qa$ in $\Pi_x\Z^m$. Then $\|a-c\|\le r$.
Distinct such centers are separated by at least $H^{-3}/q$ by
\eqref{eq:tr-dual} in Appendix~\ref{sec:tr-directions}.

Divide $E_Y^{\perp_{\rm c}}$ into cubes of side $k$ in orthonormal
coordinates. For each $i=0,\ldots,2d-1$, translate the grid by
$ik/(2d)$ in every coordinate and discard inputs whose $B$ lies within
$k/H$ of a cube boundary. For each input, each coordinate rules out at most one choice
of $i$ since $2k/H<k/(2d)$. There are at most $d$ coordinates, so one
grid retains at least half of $\mathcal T_*$. Fix such a grid and let $G$ be the center
of the cube containing $B$.

If the second distance was chosen, use the nearest point construction
for $B$ and cubes for $a$. Index distinct center pairs by $j$.
Let $\mathcal T_j$ consist of all retained inputs with centers
$(c_j,G_j)$. By \eqref{eq:tr-group},
\begin{equation}\label{eq:tr-step}
 M\sum_j|\mathcal T_j|\ge M|\mathcal T_*|/2\ge2W^{w/2}|\mathcal T|.
\end{equation}

\subsubsection*{Restricting later shifts.}
For each group $j$ define
$E_x\subseteq E_{x,j}\subseteq\R^m$ and
$E_Y\subseteq E_{Y,j}\subseteq\mathbb S^n$ by the following table.
Here $\operatorname{round}$ takes a nearest point of the indicated lattice.
\begin{equation}\label{eq:tr-enlarge}
 \begin{array}{ccc}
 \toprule
 \text{Distance in \eqref{eq:tr-hit}} & E_{x,j} & E_{Y,j}\\
 \midrule
 \text{First} & E_x+\R(qc_j) &
 E_Y+\R\,\Pi_Y\operatorname{round}_{\mathcal L}(G_j/k)\\
 \text{Second} & E_x+\R\,\Pi_x\operatorname{round}_{\Z^m}(c_j/k) &
 E_Y+\R(qG_j)\\
 \bottomrule
 \end{array}
\end{equation}

In the first row of \eqref{eq:tr-enlarge}, $\dist(a,E_{x,j})\le\|a-c_j\|\le r$ and
\[
 \dist_{\rm c}(B,E_{Y,j})
 \le \underbrace{\|B-G_j\|_{\rm c}}_{\le\sqrt d\,k/2}
   +k\,\underbrace{\dist_{\rm c}(G_j/k,\mathcal L)}_{\le\sqrt d/2}
 \le\sqrt d\,k.
\]
Applying the same calculation to the second row gives the two bounds
\begin{equation}\label{eq:tr-small}
 \bigl(\dist(a,E_{x,j}),\dist_{\rm c}(B,E_{Y,j})\bigr)
 \le
 \begin{cases}
 (r,\sqrt d\,k)&\text{first distance in \eqref{eq:tr-hit}},\\
 (\sqrt m\,k,r)&\text{second distance in \eqref{eq:tr-hit}},
 \end{cases}
\end{equation}
componentwise. These distances bound the effect of later shifts by Lemma~\ref{lem:translation}.

Both projections preserve rationality. By \eqref{eq:tr-projections}
and \eqref{eq:tr-grid} the added directions have lengths at most
$\poly(n)/k=\poly(n)qH^{14}$. Thus \eqref{eq:tr-cost} in
Appendix~\ref{sec:tr-directions} bounds each new cost by
$s+\log_W(\poly(n)qH^{14})+0.03\le s+w$ by \eqref{eq:tr-parameters}.

\subsubsection*{Constructing the current shifts.}
For the $M$ shifts of group $j$, use the equally spaced values
\begin{equation}\label{eq:tr-level}
 t_l:=(l-1)H^{72}/q^2,\qquad 1\le l\le M,\qquad 0\le t_l<H^{90},
\end{equation}
where the upper bound follows from \eqref{eq:tr-parameters}.
Round the sum of the first two terms below in the basis of
Appendix~\ref{sec:tr-round}. This gives a shift $D_{j,l}$ for $(E_x,E_Y)$
whose map satisfies, for all $Q\in\mathbb S^n$,
\begin{equation}\label{eq:translation}
 \mathcal D_{j,l}(Q)=
 \underbrace{H^{90}\big(c_j\langle F,Q\rangle_{\rm c}
             -e\langle G_j,Q\rangle_{\rm c}\big)}_{\text{choice of group }j}
 +\underbrace{t_l e\langle F,Q\rangle_{\rm c}}_{\text{choice of }l}
 +\underbrace{\Delta_{j,l}(Q)}_{\text{rounding error}} .
\end{equation}
Appendix~\ref{sec:tr-round} proves $\|D_{j,l}\|\le W^{0.97}$ and, for
$a,B$ from any two inputs of group $j$,
\begin{equation}\label{eq:tr-round-mixed}
 |a^\top\Delta_{j,l}(B)|\le\poly(n)H^{62}/q^2 .
\end{equation}

\subsection{Distinct translated inputs}\label{sec:tr-distinct}

The sum $S$ of all shifts after the current step will satisfy the
conditions below, as we verify in Section~\ref{sec:tr-count}.

\begin{lemma}[Recovering the two indices]\label{lem:tr-recover}
Let $U\in\mathcal T_j$, $U'\in\mathcal T_{j'}$ and $1\le l,l'\le M$.
Let $S,S'$ be shifts for $(E_{x,j},E_{Y,j})$ and $(E_{x,j'},E_{Y,j'})$,
respectively, with $\|S\|,\|S'\|\le W^{0.98}=H^{98}$. Then
\begin{equation}\label{eq:tr-image}
 U+D_{j,l}+S=U'+D_{j',l'}+S'
 \quad\Longrightarrow\quad j=j',\qquad l=l'.
\end{equation}
\end{lemma}

\begin{proof}
Write $\mathcal S,\mathcal S'$ for the maps of $S,S'$ in \eqref{eq:shift-map}.
Suppose the translated inputs coincide. Then
\begin{equation}\label{eq:tr-total}
 \A_{U'}-\A_U
 =\underbrace{\mathcal D_{j,l}-\mathcal D_{j',l'}}_{\text{current shifts}}
 +\underbrace{\mathcal S-\mathcal S'}_{\text{later shifts}} .
\end{equation}
All four shifts satisfy \eqref{eq:shift-def} for $(E_x,E_Y)$.
Apply \eqref{eq:tr-collision} to the total shifts in \eqref{eq:tr-total}
and project by \eqref{eq:shift-project}. Divide the first inequality by
$(e^\top x')\langle F,Y\rangle_{\rm c}$ and the second by
$(e^\top x)\langle F,Y'\rangle_{\rm c}$. Both products exceed $R^{-2T}$
by \eqref{eq:tr-distances} and \eqref{eq:tr-pivots}. Thus \eqref{eq:tr-projections} gives
\begin{equation}\label{eq:tr-decode}
 (a')^\top(\A_{U'}-\A_U)(B)\ge-R^{-8T},\qquad
 a^\top(\A_{U'}-\A_U)(B')\le R^{-8T}.
\end{equation}

\subsubsection*{Recovering the group $j$.}
Insert \eqref{eq:translation} in \eqref{eq:tr-total} and collect the errors in
\[
 \mathcal E:=\underbrace{\Delta_{j,l}-\Delta_{j',l'}}_{\text{rounding}}
            +\underbrace{\mathcal S-\mathcal S'}_{\text{later shifts}} .
\]
By \eqref{eq:tr-projections}, both pairings in \eqref{eq:tr-decode}
contain $t_l-t_{l'}$. Subtracting cancels this term and gives
\begin{equation}\label{eq:tr-separation}
 \begin{aligned}
 -2R^{-8T}
 &\le (a')^\top(\A_{U'}-\A_U)(B)-a^\top(\A_{U'}-\A_U)(B')\\
 &=-H^{90}\delta+(a')^\top\mathcal E(B)-a^\top\mathcal E(B'),\\
 \delta&:=(a-a')^\top(c_j-c_{j'})
             +\langle B-B',G_j-G_{j'}\rangle_{\rm c}.
 \end{aligned}
\end{equation}
If $j\ne j'$, the centers differ. Appendix~\ref{sec:tr-error}
gives $\delta\ge k^2/H$ and bounds the error in \eqref{eq:tr-separation}, yielding
\begin{equation}\label{eq:tr-separate-bound}
 H^{90}\delta\le2R^{-8T}+\poly(n)
 \big(\underbrace{H^{75}}_{\text{rounding}}
     +\underbrace{H^{88}}_{\text{later shifts}}\big)\delta .
\end{equation}
By \eqref{eq:tr-grid}, $q\le H^{26m}$ and \eqref{eq:precision},
$H^{90}\delta\ge H^{61}/q^2\gg R^{-8T}$.
This contradicts \eqref{eq:tr-separate-bound} for large $C_0$. Thus $j=j'$.

\subsubsection*{Recovering the shift index $l$.}
Now the group terms in \eqref{eq:translation} cancel in each pairing.
Both $S$ and $S'$ are shifts for the same enlarged pair.
By \eqref{eq:shift-project} and \eqref{eq:tr-small},
\[
 |(a')^\top\mathcal S(B)|
 \le \|S\|\,\dist(a',E_{x,j})\,\dist_{\rm c}(B,E_{Y,j})
 \le \sqrt d\,H^{98}rk .
\]
The same bound holds with $S'$ and with $a,B'$.
Using both inequalities in \eqref{eq:tr-decode} and the rounding bound
\eqref{eq:tr-round-mixed} yields
\[
 |t_l-t_{l'}|\le R^{-8T}+\poly(n)
 \big(H^{62}/q^2+H^{98}rk\big)< H^{72}/q^2 ,
\]
since $rk=H^{-39}/q^2$. This is smaller than the spacing in
\eqref{eq:tr-level}, so $l=l'$.
\end{proof}

\subsection{Counting the translated inputs}\label{sec:tr-count}

\begin{proof}[Proof of Case~1 of Lemma~\ref{lem:cases}]
If $\mathcal U=\varnothing$, the bound is immediate.
Start with $\mathcal T=\mathcal U$, both subspaces zero and $s=0$.
While $s<\xi m$, apply Section~\ref{sec:shift-construct} to the
original inputs in $\mathcal T$. For each group $j$, repeat with
\[
 (\mathcal T,E_x,E_Y,s)\ \longleftarrow\
 (\mathcal T_j,E_{x,j},E_{Y,j},s+w).
\]
Use the same recursion for all $l$ in group $j$ and stop when $s\ge\xi m$.

\subsubsection*{The sum of later shifts.}
Along a branch let $D^{(1)},\ldots,D^{(h)}$ be the successive shifts.
At step $i$, write $D^{(i)}=D_{j,l}$ and set
\begin{equation}\label{eq:tr-later}
 S:=\sum_{p=i+1}^h D^{(p)},\qquad
 U+\sum_{p=i}^h D^{(p)}
 =U+\underbrace{D_{j,l}}_{\text{current shift}}+
 \underbrace{S}_{\text{sum of later shifts}} .
\end{equation}
In particular, $S=0$ at the last step. Since the subspaces only grow,
all later shifts satisfy \eqref{eq:shift-def} for $(E_{x,j},E_{Y,j})$,
and so does their sum. Since $w\ge0.18$ by \eqref{eq:tr-parameters},
\begin{equation}\label{eq:tr-length}
 \|S\|\le\sum_{p=1}^h\|D^{(p)}\|
 \le\lceil\xi m/0.18\rceil W^{0.97}\le W^{0.98}.
\end{equation}
Hence the sum $S$ in \eqref{eq:tr-later} satisfies the hypotheses of
Lemma~\ref{lem:tr-recover} at every step.

\subsubsection*{Counting backwards.}
For $s<\xi m$ we claim that at least $2W^{(\xi m-s)/2}|\mathcal T|$
distinct translated inputs result from the current step onward.
For each $j$, before adding $D_{j,l}$, induction gives at least
$W^{(\xi m-s-w)/2}|\mathcal T_j|$ distinct inputs $U+S$.
If $s+w\ge\xi m$, this holds because $S=0$ and the factor is at most one.
Adding a fixed $D_{j,l}$ preserves this count, and \eqref{eq:tr-image}
makes the sets for different $(j,l)$ disjoint. Thus \eqref{eq:tr-step} gives
\begin{equation}\label{eq:tr-induction}
 \#\{\text{distinct translated inputs from }\mathcal T\}
 \ge M\sum_j|\mathcal T_j|\,W^{(\xi m-s-w)/2}
 \ge 2W^{(\xi m-s)/2}|\mathcal T|.
\end{equation}
At $s=0$, combine \eqref{eq:tr-induction} with the bound on total
displacement in \eqref{eq:tr-length} to obtain
\begin{equation}\label{eq:translation-count}
 2W^{\xi m/2}|\mathcal U|\le
 \#\{\text{distinct translated inputs from }\mathcal U\}
 \le (W+2W^{0.98})^{md}\le 2W^{md},
\end{equation}
since $md\le n^4$ and $C_0$ is sufficiently large. Dividing
\eqref{eq:translation-count} by $2W^{md+\xi m/2}$ gives
$\Pr\{U\in\mathcal U\}=|\mathcal U|/W^{md}\le W^{-\xi m/2}$.
\end{proof}

\section{Case 2. Rational approximation of \texorpdfstring{$x$}{x}}\label{sec:x}

In Case~2 of Lemma~\ref{lem:cases}, $\beta=F_x(A)$. Fix $A,e,\beta$
as in \eqref{eq:low-cost}. Each candidate $E\subseteq\R^m$ has
dimension $e$ and height $D=W^{\beta-0.03e}$, so
\begin{equation}\label{eq:x-cancellation}
 \underbrace{D^m}_{\text{subspace factor}}\,
 \underbrace{W^{-\beta m}}_{\text{probability factor}}
 =W^{(\beta-0.03e)m-\beta m}=W^{-0.03em}.
\end{equation}

\subsection{Counting subspaces and combining the tests}

\subsubsection*{Counting the subspaces.}
By Lemma~\ref{lem:short}, a basis of $E\cap\Z^m$ has lengths whose
product is at most $n^{O(e)}D$. Rounding each length up to a power
of two $b_j$ increases the product by at most $2^e$. For fixed
$b_1,\ldots,b_e$, the number of bases is at most
$\prod_{j=1}^e(2b_j+1)^m\le n^{O(em)}D^m$. Summing over the lists gives
\begin{equation}\label{eq:countx}
 \#\{E\}\le
 \underbrace{n^{O(em)}D^m}_{\text{bases per list}}
 \underbrace{(1+\log_2(n^{O(e)}D))^{O(e)}}_{\text{lists of lengths}}
 \le n^{O(em)}D^mW^{O(e\beta)}.
\end{equation}
The last inequality uses $D\le W^\beta$ and $1+\log_2 D=O(D)$.

\subsubsection*{Two tests for a fixed subspace.}
Fix $E\subseteq\R^m$ in \eqref{eq:countx}. For inputs assigned to $E$,
let $x_0$ be the orthogonal projection of $x$ onto $E$. By \eqref{eq:profile-x},
\begin{equation}\label{eq:projection-x}
 x_0\in E,\qquad \|x-x_0\|=\dist(x,E)\le R^{-A}.
\end{equation}
We test $Z\approx\A_U^*(x)$ first and $\A_U(Y)\approx ub$ second,
using $ZY\approx0$ in \eqref{eq:contact}. To separate the randomness,
draw independent families $V_1,\ldots,V_m$ and $P_1,\ldots,P_{m-e}$
of symmetric matrices as in \eqref{eq:aux-grids}.
Choose $B\in\Z^{m\times(m-e)}$ as in \eqref{eq:B-bounds}, with range
$E^\perp$. Since $B^\top x_0=0$,
\begin{equation}\label{eq:split-x}
 \widehat U_i:=V_i+\sum_{k=1}^{m-e} B_{ik}P_k,\qquad
 \A_{\widehat U}^*(x_0)=\A_V^*(x_0).
\end{equation}
For fixed $E$ and pivot data specified below, let $\mathcal G$ denote
the corresponding set of exceptional inputs. Membership of $\widehat U$
in $\mathcal G$ implies that both tests pass. Section~\ref{sec:xblock}
uses only $V$ for the first test. Section~\ref{sec:xrow} uses $P$ with
$V$ fixed for the second. Lemma~\ref{lem:split} and independence give
\begin{equation}\label{eq:conditional-tests}
 \begin{aligned}
 \Pr\{U\in\mathcal G\}&\le2\Pr\{\widehat U\in\mathcal G\}\\
 &\le2\Pr_V\{\text{first test passes}\}
       \sup_V\Pr_P\{\text{second test passes at }V\}.
 \end{aligned}
\end{equation}
We sum over the choices of $E$ and pivot data without conditioning on them.

\subsubsection*{The projected matrix.}
By \eqref{eq:encoding} and \eqref{eq:precision}, $m,n\le N$, $W\le2^N$
and each fixed coefficient has magnitude at most $2^N$.
Each entry of $U,V,P,\widehat U$ is $O(W)$ by \eqref{eq:grid} and
Appendix~\ref{sec:separate} in both Cases~2 and~3. Hence
\begin{equation}\label{eq:input-norms}
 \max\Bigl\{\|b\|,\;
 \underbrace{\|\A\|_{\rm op}}_{\le\sqrt m\max_{1\le i\le m}\|A_i\|},\;
 \max_{0\le i\le m}\|A_i\|\Bigr\}\le 2^{O(N)}.
\end{equation}
For $\widehat U\in\mathcal G$, apply \eqref{eq:contact} at $\widehat U$.
By \eqref{eq:split-x}, \eqref{eq:input-norms} and \eqref{eq:projection-x},
\begin{equation}\label{eq:x-projection}
 \|Z-\A_V^*(x_0)\|
 \le R^{-20T}+\|\A_{\widehat U}\|_{\rm op}\underbrace{\|x-x_0\|}_{\le R^{-A}}
 \le R^{-A+1}.
\end{equation}
Since $Z\succeq0$, \eqref{eq:x-projection} implies
\begin{equation}\label{eq:zx}
 Z_*:=\A_V^*(x_0)+R^{-A+2}I\succeq R^{-A+1}I,\qquad
 \|Z_*Y\|\le R^{-A+3}.
\end{equation}
Indeed, by \eqref{eq:contact} and \eqref{eq:x-projection},
\[
 \|Z_*Y\|\le
 \underbrace{\|ZY\|}_{\le R^{-20T}}+
 \underbrace{\|Z_*-Z\|_{\rm op}}_{\le R^{-A+1}+R^{-A+2}}\,
 \underbrace{\|Y\|}_{\le n}\le R^{-A+3}.
\]

\subsubsection*{Counting equations and parameters.}
Take the least integer $k\ge1$ with $H:=k(k+1)/2\ge m$. Then
$H\le\min(d,3m)$. Eliminate $Z_*$ by largest-diagonal pivots
(Appendix~\ref{sec:elimination}). Use the precisions
$0=s_0<s_1<\cdots<s_L=A-100$ in \eqref{eq:stages},
where $L=O(1+\log\log m)$ and $s_i-s_{i-1}>n^{10}$.
Record the last $k$ pivot indices in order and, for $1\le i\le L$, set
\begin{equation}\label{eq:pivotcounts}
 j_i:=\min\{k,\#\{\text{pivots}\le R^{-s_i}\}\},\qquad
 h_i:=j_i(j_i+1)/2,\qquad H\ge h_1\ge\cdots\ge h_L .
\end{equation}
The indices and counts in \eqref{eq:pivotcounts} have at most
$n^k(k+1)^L=n^{O(m)}$ possible values. For each choice,
the Schur complement for the last $j_i$ pivots has $h_i$ upper triangular
entries. Sections~\ref{sec:xblock} and~\ref{sec:xrow} give the counts
below. We omit the $P$ test when $j_i=k$, since $h_i=H\ge m$.
\begin{equation}\label{eq:x-counts}
\begin{array}{lccc}
\toprule
 \text{Random data}&\text{Equations}&\text{Parameters}&\text{Excess equations}\\
\midrule
 V & H & \underbrace{H-h_i}_{\text{Cholesky factor}}+\underbrace{e}_{x_0}
 & (h_i-e)_+\\[5pt]
 P & m-e & \underbrace{h_i}_{\text{block of }Y}+\underbrace{e+1}_{x_0,u}
 & (m-h_i-2e-1)_+\\[3pt]
\bottomrule
\end{array}
\end{equation}

\subsubsection*{From excess equations to probability.}
In each test in \eqref{eq:x-counts}, let $J$ count independent rows
and $d_i$ count shared parameters at stage $i$, in order of increasing
precision. A test passes if some parameters fit all rows at the finest
stage and satisfy \eqref{eq:multi-event}. The latter requires that,
holding these parameters fixed, an independent copy of each row passes
at four times the stage-$i$ tolerance with probability at most
$W^{-\alpha_i}$. Lemma~\ref{lem:multi} in Appendix~\ref{sec:multi}
with at most $e+1$ distinguished parameters gives
\begin{equation}\label{eq:saving}
 \begin{aligned}
 \Pr\{\text{test passes}\}
 &\le n^{O((e+1)L)}\exp(O(JL^2))W^{-S},\\
 S&:=\sum_{i=1}^L(\alpha_i-\alpha_{i-1})
          \underbrace{(J-d_i)_+}_{\text{excess equations}}
   =\sum_{q=1}^J\max\{\alpha_i:q\le J-d_i\}.
 \end{aligned}
\end{equation}
Here $\alpha_0:=0$, $(r)_+:=\max\{r,0\}$ and $\max\varnothing:=0$.
Sections~\ref{sec:xblock} and~\ref{sec:xrow} verify the resampling
bounds and the transfer to coarser stages in \eqref{eq:multi-transfer}.

For the fractions $0=u_0<\cdots<u_L=1$ defining $s_i$ in
\eqref{eq:stages}, Lemma~\ref{lem:paired} gives the following exponents.
\begin{equation}\label{eq:x-order}
 \begin{array}{lcll}
 \toprule
 \text{Test} & \text{Order} & \text{Tolerance} & \text{Resampling exponent}\\
 \midrule
 V & i=1,\ldots,L & R^{-s_i+20} & \phi_i:=\beta u_i^{1/8}+0.04\\
 P & i=L,\ldots,1 & R^{-A+s_i+20} & \psi_i:=\beta(1-u_i)^{1/8}+0.04\\
 \bottomrule
 \end{array}
\end{equation}
Use these lists in \eqref{eq:saving} in the indicated orders, omitting
$j_i=k$ for $P$. Denote the resulting exponents by $S_V$ and $S_P$.

\subsubsection*{Combining the two exponents.}
Split $\{1,\ldots,m\}$ into $q\le h_i$ for $V$ and $q>h_i$ for $P$.
By \eqref{eq:x-counts}, the excess counts fall short of these sizes
by at most $e$ and $2e+1$, respectively. Losing one equation at
each stage reduces $S$ in \eqref{eq:saving} by at most $\alpha_L$.
Count $q$ from $1$ up for $V$ and from $m$ down for $P$.
Since $\phi_i,\psi_i\le\beta+1$ by \eqref{eq:x-order},
\begin{align}
 S_V&\ge\sum_{q=1}^m\max\{\phi_i:h_i\ge q\}-e(\beta+1),
       \label{eq:xfirst}\\
 S_P&\ge\sum_{q=1}^m\max\{\psi_i:h_i<q\}-(2e+1)(\beta+1).
       \label{eq:xsecond}
\end{align}
For each $q$, take the last $i$ with $h_i\ge q$, or $i=0$ if none
exists. By \eqref{eq:pivotcounts}, \eqref{eq:exponents} and
\eqref{eq:pay}, with $\phi_0=0$ and $\psi_{L+1}:=0$,
\[
 \max_{l:\,h_l\ge q}\phi_l+\max_{l:\,h_l<q}\psi_l
 =\phi_i+\psi_{i+1}\ge\beta+0.03 .
\]
Summing in \eqref{eq:xfirst}--\eqref{eq:xsecond} and using $\beta\ge 0.03e\ge 0.03$ gives
\begin{equation}\label{eq:x-sum}
 S_V+S_P\ge m(\beta+0.03)-\underbrace{(3e+1)(\beta+1)}_{O(e\beta)}.
\end{equation}
The bound \eqref{eq:xsecond} is uniform in $V$. Apply
\eqref{eq:conditional-tests} with \eqref{eq:saving} and \eqref{eq:x-sum}.
Summing over
\eqref{eq:countx} and \eqref{eq:pivotcounts} and using
\eqref{eq:x-cancellation} bounds the probability by
\begin{equation}\label{eq:xend}
 n^{O(em)}\exp(O(mL^2))W^{-0.03em-0.03m+O(e\beta)}
 \le n^{O(em)}W^{-0.03em+O(e\beta)}.
\end{equation}
Here $L^2=O(\log n)$ by Appendix~\ref{sec:precisions} and $W\ge n^{C_0}$
for sufficiently large $C_0$.

\subsection{Testing the last principal block}\label{sec:xblock}

To prove \eqref{eq:xfirst}, place the recorded indices last and
fix each $V_i$ outside the last $k\times k$ principal block.
Partition $Z_*$ in \eqref{eq:zx} and factor the Schur complement,
\begin{equation}\label{eq:x-schur}
 Z_*=\begin{pmatrix}D_1&Q\\ Q^\top&D_2\end{pmatrix},\qquad
 D_2-Q^\top D_1^{-1}Q=C_*C_*^\top .
\end{equation}
Omit empty blocks. At stage $i$, delete the last $j_i$ columns of the
lower triangular Cholesky factor $C_*$ to obtain $C$. This removes
$1+\cdots+j_i=h_i$ entries. By \eqref{eq:pivotcounts} and
Appendix~\ref{sec:elimination}, $C_*C_*^\top-CC^\top$ is supported
on the last $j_i\times j_i$ block, with entries of modulus at most $R^{-s_i}$.

For each candidate $x_0$, $D_1$ and $Q$ in \eqref{eq:x-schur}
use only the fixed entries.
At each of the $H$ upper triangular positions $p$ of $D_2$, the random part is
$\sum_{l=1}^m(V_l)_p(x_0)_l$. The rows $((V_l)_p)_{l=1}^m$ are independent
by \eqref{eq:V-grid}. For $i=1,\ldots,L$, test
\begin{equation}\label{eq:x-block-test}
 \left|(D_2-Q^\top D_1^{-1}Q-CC^\top)_p\right|\le R^{-s_i+20}.
\end{equation}
In Lemma~\ref{lem:multi}, only the $e$ coordinates of $x_0$ in $E$
are distinguished.
The denominator $\det D_1$ has degree at most $n$ in these coordinates
and is nonzero by \eqref{eq:zx}.
The $H-h_i$ entries of $C$ occur quadratically.

Use the common box of Appendix~\ref{sec:multi}. For every $l$, bound
the retained entries in the last $j_l$ columns by $R^{-s_l/2}$ in modulus,
as guaranteed by the pivot rule. Deleting columns to pass from $i$
to $i-1$ changes each residual in \eqref{eq:x-block-test} by at most
\[
 kR^{-s_{i-1}}\le W^{-100n^4}R^{-s_{i-1}+20}.
\]
This proves \eqref{eq:multi-transfer}. The true factor with its last
$j_L$ columns deleted satisfies \eqref{eq:x-block-test} at stage $L$.
For an independent copy $z'$ of a row and any $\gamma$, \eqref{eq:projection-x} gives
\[
 |(z')^\top x_0-\gamma|\le4R^{-s_i+20}
 \ \Longrightarrow\
 |(z')^\top x-\gamma|\le4R^{-s_i+20}+\|z'\|R^{-A}\le R^{-s_i+40}.
\]
Thus \eqref{eq:exponents} bounds the resampling probability in
\eqref{eq:multi-event} by $W^{-\phi_i}$.
Lemma~\ref{lem:multi} with the $V$ counts in \eqref{eq:x-counts}
proves \eqref{eq:xfirst} uniformly over the fixed entries.

\subsection{Testing the row equations}\label{sec:xrow}

To prove \eqref{eq:xsecond}, fix $V$ and the ordered pivot indices.
The matrices $P_p$ in \eqref{eq:P-grid} remain independent. Omit stages
with $j_i=k$, since $h_i=H\ge m$. If no stages remain, $S_P\ge0$ suffices.

\subsubsection*{The last block in pivot coordinates.}
Write $Z_*=L_Z\Delta L_Z^\top$ and set $G:=L_Z^\top YL_Z$.
By \eqref{eq:pivot-identity},
\begin{equation}\label{eq:liftx}
 Y=L_Z^{-\top}GL_Z^{-1},\qquad \Delta G=L_Z^{-1}(Z_*Y)L_Z .
\end{equation}
By \eqref{eq:contact} and Appendix~\ref{sec:elimination}, $Y$ and
$L_Z$ have entries of modulus at most one, so $|G_{ab}|\le n^2$.
Each pivot preceding the last $j_i$ exceeds $R^{-s_i}$.
By \eqref{eq:zx}, \eqref{eq:liftx} and symmetry,
\begin{equation}\label{eq:x-small-entries}
 |G_{ab}|\le R^{s_i}\|L_Z^{-1}\|\,\|Z_*Y\|\,\|L_Z\|
 \le R^{-A+s_i+4}\qquad\bigl(\min(a,b)\le n-j_i\bigr).
\end{equation}

Let $G_i$ be the last $j_i\times j_i$ block of $G$ and $T_i$ the last
$j_i$ columns of $L_Z^{-\top}$. The entries of $L_Z^{-\top}$ are bounded by $2^n$.
By \eqref{eq:liftx} and \eqref{eq:x-small-entries},
\begin{equation}\label{eq:grapherror}
 \|Y-T_iG_iT_i^\top\|\le n^3 4^n R^{-A+s_i+4}\le R^{-A+s_i+5},
\end{equation}
where the product is zero for $j_i=0$.

Since $Z_*L_Z^{-\top}=L_Z\Delta$, column $p$ of $L_Z^{-\top}$ is
one at $p$, zero below $p$, and satisfies
\[
 (Z_*)_{<p,<p}(L_Z^{-\top})_{<p,p}=-(Z_*)_{<p,p}.
\]
For a recorded $p$, the preceding index set is known and its internal
order does not affect the solution in the original coordinates.
Thus $T_i$ is rational in $x_0$. The product of the leading determinants
for the recorded columns gives a common denominator of degree at most $n^2$.

\subsubsection*{One test per independent matrix.}
Let $B^\dagger:=(B^\top B)^{-1}B^\top$. By \eqref{eq:B-bounds},
$B^\dagger B=I$ and $\|B^\dagger\|_{\rm op}=1/\sigma_{\min}(B)\le1$.
Thus \eqref{eq:split-x} and \eqref{eq:contact} give
\[
 \big\|(\langle P_p,Y\rangle)_{p=1}^{m-e}
             -B^\dagger(ub-\A_V(Y))\big\|
 =\big\|B^\dagger(\A_{\widehat U}(Y)-ub)\big\|\le R^{-20T}.
\]
At stage $i$ replace $Y$ by $T_iMT_i^\top$ for a symmetric $j_i\times j_i$
matrix $M$. For $1\le p\le m-e$ test
\begin{equation}\label{eq:rowx}
 \left|\langle P_p,T_iMT_i^\top\rangle-
 [B^\dagger(ub-\A_V(T_iMT_i^\top))]_p\right|
 \le R^{-A+s_i+20}.
\end{equation}
Run \eqref{eq:rowx} in decreasing order of $i$. By \eqref{eq:stages}
and \eqref{eq:pivotcounts}, the tolerances decrease and the number
$h_i+e+1$ of parameters is nondecreasing. Taking $M=G_i$ changes
each residual by at most
\[
 (\|P_p\|+\|\A_V\|_{\rm op})\|Y-T_iG_iT_i^\top\|
 \le R^{-A+s_i+7}
\]
by \eqref{eq:input-norms} and \eqref{eq:grapherror}, uniformly in $P_p$.
The finest stage therefore passes. Since it has the smallest $s_i$,
resampling $P_p$ at any retained tolerance in \eqref{eq:multi-event} gives
\[
 \underbrace{4R^{-A+s_i+20}}_{\text{resampling tolerance}}
 +\underbrace{R^{-A+s_i+7}}_{\text{error at the finest stage}}
 \le R^{-A+s_i+40}.
\]
Hence \eqref{eq:exponents} gives $W^{-\psi_i}$ in \eqref{eq:multi-event}.

\subsubsection*{Passing to a coarser stage.}
Use the common box of Appendix~\ref{sec:multi} with the product
of leading determinants above. Bound the recorded columns of $L_Z^{-\top}$
entrywise by $2^n$ and $M$ by $n^2$. For each $l>i$ impose the bound
$R^{-A+s_l+4}$ on entries of $M$ outside its last $j_l\times j_l$
block. The true $G_i$ satisfies these bounds by \eqref{eq:x-small-entries}.
Only the coordinates of $x_0$ are distinguished. For fixed $x_0$ the residuals
are affine in $M,u$. The entry bounds on $M$ use $O(h_i L)$ inequalities,
with $h_i\le3m=O(m-e)$ by \eqref{eq:low-cost}.

To pass to stage $i+1$, keep the last $j_{i+1}\times j_{i+1}$ block
of $M$. All remaining restrictions persist. As in \eqref{eq:grapherror},
the discarded entries change $T_iMT_i^\top$ by at most
$R^{-A+s_{i+1}+5}$ in norm, hence each residual by at most
\[
 (\|P_p\|+\|\A_V\|_{\rm op})R^{-A+s_{i+1}+5}
 \le R^{-A+s_{i+1}+7}\le W^{-100n^4}R^{-A+s_{i+1}+20}.
\]
This verifies \eqref{eq:multi-transfer}. Applying Lemma~\ref{lem:multi}
with the $P$ counts in \eqref{eq:x-counts} gives \eqref{eq:xsecond}.
Thus \eqref{eq:xend} proves Case~2 of Lemma~\ref{lem:cases}.

\section{Case 3. Rational approximation of \texorpdfstring{$Y$}{Y}}\label{sec:y}

In Case~3 of Lemma~\ref{lem:cases}, $\beta=F_Y(A)$. Fix $A,e,\beta$
as in \eqref{eq:low-cost}. We count the candidate subspaces $E\subseteq\mathbb S^n$
using pivot columns.

\subsection{Counting by pivot columns}\label{sec:ycount}

Fix a candidate $E$. For inputs assigned to $E$, let $Y_0$ be the
closest matrix in $E$ to $Y$ under $\|\cdot\|_{\rm c}$. By
\eqref{eq:coefficients} and \eqref{eq:profile-Y},
\begin{equation}\label{eq:projection-Y}
 Y_0\in E,\qquad \|Y-Y_0\|\le\|Y-Y_0\|_{\rm c}
 =\dist_{\rm c}(Y,E)\le R^{-A}.
\end{equation}
Here we test $\A_U(Y)\approx ub$ first and $Z\approx\A_U^*(x)$ second.
Using only $E$, choose symmetric integer matrices $B_1,\ldots,B_{d-e}$
as in \eqref{eq:matrix-basis}. They form a basis of $E^\perp$ for the
trace inner product. Draw $V_1,\ldots,V_m\in\mathbb S^n$ and
$P\in\Z^{m\times(d-e)}$ independently as in \eqref{eq:aux-grids}.
Since $\langle B_k,Y_0\rangle=0$ for every $k$,
\begin{equation}\label{eq:split-Y}
 \widehat U_i:=V_i+\sum_{k=1}^{d-e}P_{ik}B_k,\qquad
 \A_{\widehat U}(Y_0)=\A_V(Y_0).
\end{equation}
For exceptional $\widehat U$ assigned to $E$, set
\begin{equation}\label{eq:ypivotH}
 H:=Y_0+2R^{-A}I\succeq R^{-A}I,\qquad
 S_*:=\A_{\widehat U}^*(x).
\end{equation}
The matrix bound follows from $Y\succeq0$ and
$\|Y-Y_0\|\le\|Y-Y_0\|_{\rm c}\le R^{-A}$ in \eqref{eq:projection-Y}.
By \eqref{eq:contact} and \eqref{eq:input-norms},
\begin{equation}\label{eq:ypivotSH}
 \|S_*H\|\le
 \underbrace{\|S_*-Z\|\|Y\|}_{\le nR^{-20T}}+
 \underbrace{\|ZY\|}_{\le R^{-20T}}+
 \underbrace{\|S_*\|_{\rm op}}_{\le R}
 \underbrace{\|H-Y\|}_{\le(1+2\sqrt n)R^{-A}}
 \le R^{-A+3}.
\end{equation}

Use the fractions $0=u_0<\cdots<u_L=1$ and precisions
$s_0<\cdots<s_L$ in \eqref{eq:stages}.
Record the largest-diagonal pivots of $H$ in order. Keep the $r$
pivots of size at least $R^{-s_L}$, where $s_L=A-100$ by
\eqref{eq:stages}. The first is at least one by $\max_jY_{jj}=1$
and $\|Y-Y_0\|\le R^{-A}$. Assign each retained pivot to the first
band $i\in\{0,\ldots,L-1\}$ for which it is at least $R^{-s_{i+1}}$.
For $1\le i\le L$, the pivots remaining after bands $0,\ldots,i-1$
are at most $R^{-s_i}$.

The \emph{core} consists of the positions on and below the diagonal
in the first $r$ columns in pivot order. Let $N_i$ count positions
through band $i$ and $j_i^+$ count positions in band $i$ beyond
the first $m$. Then
\begin{equation}\label{eq:core}
 J:=N_{L-1}=nr-r(r-1)/2,\qquad
 \sum_{l=0}^i j_l^+=(N_i-m)_+ .
\end{equation}

\begin{lemma}[Counting subspaces by pivot columns]\label{lem:labels}
For fixed $A,e,\beta$, the pairs $(Y,E)$ in Case~3 can
be partitioned into at most
\begin{equation}\label{eq:y-classes}
 n^{O(em+J)}W^{O(e\xi m)}
 D^{\min(m,J)}
 \prod_{i=0}^{L-1} W^{[\beta(1-u_i^{1/8})+0.001]j_i^+}
\end{equation}
classes for each choice of the band sizes. Each class fixes $E$,
the pivot order and the bands.
\end{lemma}

The proof is in Appendix~\ref{sec:labels}.

\subsubsection*{Combining the two tests.}
For each class in Lemma~\ref{lem:labels} and choice of minor in
\eqref{eq:minor}, apply \eqref{eq:conditional-tests} using
\eqref{eq:split-Y}. We sum over these choices without conditioning on them.
Section~\ref{sec:y-row} tests $m$ matrices $V_i$ at one precision.
Section~\ref{sec:y-pivots} then fixes $V$ and tests columns of $P$
in decreasing order of the band index $i$.
With $\psi_{i+1}=\beta(1-u_{i+1})^{1/8}+0.04$ from \eqref{eq:x-order},
the two exponents in \eqref{eq:saving} satisfy
\begin{align}
 S_V&\ge (m-e-1)_+(\beta+0.04),\label{eq:yfirst}\\
 S_P&\ge\sum_{i=0}^{L-1}j_i^+\psi_{i+1}-2e(\beta+1).
       \label{eq:ysecond}
\end{align}
By \eqref{eq:low-cost}, \eqref{eq:yfirst} and \eqref{eq:extrapay},
\[
 \begin{aligned}
 S_V-\min(m,J)\log_W D
 &\ge m(\beta+0.04)-O(e\beta)-m(\beta-0.03e)\\
 &=0.03em+0.04m-O(e\beta),\\
 \psi_{i+1}-[\beta(1-u_i^{1/8})+0.001]&\ge0.029 .
 \end{aligned}
\]
The second bound applies to all $(J-m)_+$ extra positions in
\eqref{eq:core}. Combining \eqref{eq:yfirst}--\eqref{eq:ysecond} by
\eqref{eq:conditional-tests} and summing over \eqref{eq:y-classes} bounds the probability for fixed band sizes by
\begin{equation}\label{eq:yend}
 n^{O(em+J)}\exp(O((m+J)L^2))
 W^{-0.03em-0.04m-0.029(J-m)_++O(e\xi m)} .
\end{equation}
This includes $n^{O(J)}$ choices of the columns defining the minor
in \eqref{eq:minor}. Since $L^2=O(\log n)$ and $W\ge n^{C_0}$, for
sufficiently large $C_0$ we have
\[
 n^{O((J-m)_+)}\exp(O((J-m)_+L^2))\le W^{0.029(J-m)_+}.
\]
Summing \eqref{eq:yend} over at most $(d+1)^L$ choices of band sizes
gives the bound in Case~3 of Lemma~\ref{lem:cases}.

\subsection{Testing the row equations}\label{sec:y-row}

To prove \eqref{eq:yfirst}, take the basis $Q_1,\ldots,Q_e$ of
$E\cap\mathcal L$ from Lemma~\ref{lem:short} and write
$Y_0=\sum_{j=1}^e\theta_jQ_j$ with $\theta\in\R^e$.
By \eqref{eq:unchanged}, \eqref{eq:contact} and \eqref{eq:projection-Y},
\begin{equation}\label{eq:y-row-test}
 \|\A_V(Y_0)-ub\|=\|\A_{\widehat U}(Y_0)-ub\|
 \le \|\A_{\widehat U}(Y)-ub\|+\|\A_{\widehat U}\|_{\rm op}\|Y-Y_0\|\le R^{-A+2}.
\end{equation}
Apply Lemma~\ref{lem:multi} with one stage and tolerance $R^{-A+20}$.
The $m$ rows in \eqref{eq:y-row-test} share $e+1$ parameters $\theta,u$
in the common box of Appendix~\ref{sec:multi}. For each $i$, keep
$Y_0,u$ fixed and replace $V_i$ by an independent copy $V_i'$. For any
$\gamma\in\R$,
\[
 |\langle V_i',Y_0\rangle-\gamma|\le4R^{-A+20}
 \quad\Longrightarrow\quad
 |\langle V_i',Y\rangle-\gamma|\le4R^{-A+20}+\|V_i'\|R^{-A}\le R^{-A+21}.
\]
By \eqref{eq:profile-probability-Y}, \eqref{eq:both} and \eqref{eq:choice-size},
the exponent for a fresh row is at least
\[
 F_Y(A-22)+0.06\ge\beta(1-22/A)^{1/8}+0.06\ge\beta+0.04.
\]
For one stage \eqref{eq:saving} gives \eqref{eq:yfirst},
\[
 S_V\ge
 \big(\underbrace{m}_{\text{rows}}-\underbrace{(e+1)}_{\theta,u}\big)_+
 \underbrace{(\beta+0.04)}_{\text{one row}} .
\]

\subsection{Testing the pivot columns}\label{sec:y-pivots}

Fix $V$. If $J\le m$, then $j_i^+=0$ by \eqref{eq:core}, so
$S_P\ge0$ gives \eqref{eq:ysecond}. Assume $J>m$.

\subsubsection*{One equation per position.}
Recall $H,S_*$ from \eqref{eq:ypivotH}. Write
$H=L_H\diag(\delta)L_H^\top$. For symmetric $S$, define
\begin{equation}\label{eq:pivotmap}
 \mathcal C(S)_{jl}:=(L_H^\top S L_H)_{jl},
 \qquad 1\le l\le r,\quad l\le j\le n .
\end{equation}
Transposing \eqref{eq:pivot-identity} with $M=H$ and $G=S_*$ gives
$(L_H^\top S_*L_H)\diag(\delta)=L_H^\top S_*H L_H^{-\top}$.
For column $l$ in band $i$, $\delta_l\ge R^{-s_{i+1}}$.
Thus \eqref{eq:ypivotSH} and Appendix~\ref{sec:elimination} give
\begin{equation}\label{eq:ylift}
 |\mathcal C(S_*)_{jl}|
 \le\frac{\|L_H\|\|S_*H\|\|L_H^{-1}\|}{\delta_l}
 \le R^{-A+s_{i+1}+4}.
\end{equation}

\subsubsection*{Choosing independent columns.}
Let $B_{d-e+1},\ldots,B_d$ be a fixed orthonormal basis of $E$ for
the trace inner product. Set $C_H:=[\mathcal C(B_1)\ \cdots\ \mathcal C(B_d)]\in\R^{J\times d}$.
Given $h$ at the $J$ positions in \eqref{eq:pivotmap}, fill the remaining
lower triangle with zeros and reflect to obtain $M\in\mathbb S^n$.
Expanding $L_H^{-\top}ML_H^{-1}=\sum_{k=1}^d z_kB_k$ gives a right
inverse $h\mapsto z$ of $C_H$. By orthogonality and \eqref{eq:matrix-basis},
\[
 C_Hz=h,\qquad
 \|z\|\le\Big\|\sum_{k=1}^d z_kB_k\Big\|\le\|L_H^{-1}\|^2\|M\|
 \le\sqrt2\,\|L_H^{-1}\|^2\|h\|.
\]
Choose a $J\times J$ submatrix $D_*$ of $C_H$ maximizing $|\det D_*|$.
It is nonsingular. Each entry of $D_*^{-1}C_H$ has modulus at most one
by Cramer's rule and maximality. Multiplying by the right inverse and
using Appendix~\ref{sec:elimination} gives
\begin{equation}\label{eq:minor}
 \|D_*^{-1}\|\le
 \underbrace{\|D_*^{-1}C_H\|}_{\le\sqrt{Jd}}
 \sqrt2\,\|L_H^{-1}\|^2\le R .
\end{equation}

There are at most $\binom{d}{J}\le n^{2J}$ choices. Keep the original
column indices of $D_*$ for the rows of $D_*^{-1}$. Let $K$ consist of
the selected indices $k\le d-e$, so $|K|\ge J-e$. Fix $P$ outside $K$.
For $p\in K$, \eqref{eq:split-Y} gives
\begin{equation}\label{eq:preinv}
 [D_*^{-1}\mathcal C(S_*)]_p=P_{:,p}^\top x+
 \underbrace{\Big[D_*^{-1}\mathcal C\Big(\A_V^*(x)+
       \sum_{\substack{1\le l\le d-e\\l\notin K}}(P_{:,l}^\top x)B_l\Big)\Big]_p}_{\text{fixed for given }x,\theta}.
\end{equation}

\subsubsection*{Preserving the different precisions.}
For $i=L-1,\ldots,0$, let $\eta\in\R^J$ vanish through band $i$.
In each band $l>i$, bound its entries by $R^{-A+s_{l+1}+4}$
in modulus. For $p\in K$, test
\begin{equation}\label{eq:postinv}
 \big|[D_*^{-1}(\mathcal C(S_*)-\eta)]_p\big|
 \le R^{-A+s_{i+1}+20}.
\end{equation}
At $i=0$, take the free entries of $\eta$ from $\mathcal C(S_*)$.
By \eqref{eq:minor}, \eqref{eq:ylift} and \eqref{eq:preinv}, each
residual is at most
\[
 \|D_*^{-1}\|\|\mathcal C(S_*)-\eta\|
 \le R\sqrt J\,R^{-A+s_1+4}\le R^{-A+s_1+6}.
\]
To pass from $i$ to $i+1$, zero band $i+1$. This changes each residual
by at most $R^{-A+s_{i+2}+6}$, proving \eqref{eq:multi-transfer}
since $R^{-14}\le W^{-100n^4}$.
By \eqref{eq:preinv}, resampling $P_{:,p}$ with the finest parameters
fixed changes only $P_{:,p}^\top x$ in row $p$.
Since $4R^{-A+s_{i+1}+20}\le R^{-A+s_{i+1}+40}$,
\eqref{eq:exponents} gives exponent $\psi_{i+1}$ in \eqref{eq:multi-event}.

Only $\theta$ is distinguished. Each entry of $L_H$ is a ratio of
minors of $H$. Squaring the product of the leading denominators clears
the denominators in $\mathcal C$. By the adjugate formula, $D_*^{-1}$
and the coefficients in \eqref{eq:postinv} have a common denominator
of polynomial degree in $\theta$, nonzero at the chosen parameters.
In the common box of Appendix~\ref{sec:multi}, impose $\|D_*^{-1}\|\le R$
by clearing the squared denominator. This preserves the transfer bound
for all allowed parameters. For fixed $\theta$ the residuals are affine
in $x,\eta$.

\subsubsection*{Counting the tests.}
The $|K|$ columns $P_{:,p}$ in \eqref{eq:postinv} are independent.
The row count in \eqref{eq:saving} is now $|K|$, while $J$ counts
positions in \eqref{eq:core}. Since $|K|\ge J-e$, the excess satisfies
\begin{equation}\label{eq:y-excess}
 \left[|K|-\underbrace{(m+e)}_{x,\theta}
           -\underbrace{(J-N_i)}_{\text{free entries of }\eta}\right]_+
 \ge (N_i-m)_+-2e.
\end{equation}
With $\psi_{L+1}=0$, apply \eqref{eq:saving} in decreasing order
of $i$. By \eqref{eq:core} and \eqref{eq:y-excess},
\[
 S_P\ge\sum_{i=0}^{L-1}(\psi_{i+1}-\psi_{i+2})\sum_{l=0}^i j_l^+
                -2e\psi_1
      =\sum_{l=0}^{L-1}j_l^+\psi_{l+1}-2e\psi_1.
\]
Since $\psi_1\le\beta+1$ by \eqref{eq:exponents}, this proves
\eqref{eq:ysecond}. Thus \eqref{eq:yend} proves Case~3 of Lemma~\ref{lem:cases}.

\section{Conclusion}\label{sec:conclusion}

For both primal and dual semidefinite feasibility, randomizing
$O(\log n)$ low bits per independent entry suffices for an exact
decision in polynomial time in expectation and with high probability,
regardless of the high bits. We do not know whether a constant number
of random bits per entry suffices for the expected bound. Our smoothed
analysis also leaves open whether exact semidefinite feasibility can
be decided in polynomial time in the worst case.

\section*{Declaration of generative AI and AI-assisted technologies}

During the preparation of this work, the authors used OpenAI Codex to
assist with developing and checking mathematical arguments, formalizing
Theorem~\ref{thm:main} in Lean~4,
and drafting and revising the manuscript.
The authors take full responsibility for the content of this work.

\appendix
\section{Primal feasibility}
\subsection{Cost of the tests}\label{sec:tests}

\begin{proof}[Proof of Lemma~\ref{lem:algorithm}]
Under \eqref{eq:grid}, each $(\bar A_i)_{jk}=a/q$ becomes
$(a+q(U_i)_{jk})/q$. By \eqref{eq:encoding}, the perturbed input
has $O(N)$ bits.

\smallskip
\noindent\emph{Exact decision.}
Replacing each equality in \eqref{eq:P} by two inequalities gives
$2m$ constraints on a positive semidefinite matrix of order $n$.
Porkolab and Khachiyan~\cite{pk} give a $(2n)^{O(m)}\poly(N)$ bit bound.

\subsubsection*{Approximating $f_{\rm P}$.}
Set $D:=4n(m+1)\max\{1,\|b\|_\infty,\max_{i,j,k}|(A_i)_{jk}|\}$,
where $1\le i\le m$. By \eqref{eq:encoding}, $\log_2 D=O(N)$.
On each of the $2m$ faces $x_i=\pm1$ of $[-1,1]^m$ maximize
$w\in[-2D,2D]$ subject to
\begin{equation}\label{eq:face-sdps}
 \A^*(x)\succeq wI,\qquad -b^\top x\ge w .
\end{equation}
On the box, $\max\{|b^\top x|,\|\A^*(x)\|_{\rm op}\}\le D$.
Thus the bounds on $w$ preserve the optimum, and $f_{\rm P}$ in
\eqref{eq:fP} is the largest face optimum.

Center two balls in the free coordinates at the face midpoint with
$w=-3D/2$. The ball of radius $1/4$ stays in the box and satisfies
\eqref{eq:face-sdps} since $w\le-3D/2+1/4<-D$. The ball of radius
$5D$ contains the feasible set on this face.
Put all slacks on one block diagonal. The linear part $L$ of this
map satisfies $\|h\|\le\|Lh\|\le\poly(D,n,m)\|h\|$ since the box
slacks include every free coordinate up to sign. Thus in the affine
image the inner radius remains valid and the outer radius grows
by at most a factor $\poly(D,n,m)$.

The ellipsoid method for weak SDP optimization~\cite[Theorem~1.1]{dkv} gives $|\hat f_{\rm P}-f_{\rm P}|\le\epsilon/2$
in time polynomial in $N$ and $\log_2(2/\epsilon)$. By
\eqref{eq:encoding} and \eqref{eq:precision},
\[
 \log_2(2/\epsilon)=1+100n^{160}(N+2)^{100}=\poly(N)
 \qquad(n\le N).
\]
This proves the bound on $T_{\rm sign}$ in \eqref{eq:exact-time}.
\end{proof}

\subsubsection*{When only the perturbed data are given.}
Let $M$ be the perturbed input length. Adding an $\ell$-bit integer
preserves the reduced denominator, so \eqref{eq:encoding} gives
\[
 M=O(N),\qquad N=O(M+md\ell),\qquad M\ge\ell\implies N=O(M^2),
\]
where $md\le M$. By \eqref{eq:precision}, some fixed integer polynomial
$P$ satisfies $2^{-P(M)}\le\epsilon/2$ whenever $M\ge\ell$.

Use $2^{-P(M)}$ as both the error bound and the sign threshold.
This costs $\poly(N)$, certifies only correct signs, and preserves
\eqref{eq:switch} for $M\ge\ell$. Distinct draws give distinct inputs,
so fewer than $2^\ell$ draws have $M<\ell$.
For $m\ge m_0$ and $b\ne0$, \eqref{eq:smallP} gives, with $c\le1$,
\[
 \Pr\{\text{exact test is invoked}\}
 \le\underbrace{\Pr\{|f_{\rm P}|\le\epsilon\}}_{\le W^{-cm}}
    +\underbrace{\Pr\{M<\ell\}}_{\le 2^\ell/W^{md}=W^{1-md}}
 \le 2W^{-cm},
\]
since $W=2^\ell$ and $m<d$.
Thus using the perturbed input length at most doubles the
probability bound used in the proof of Theorem~\ref{thm:main}.

\subsection{Approximate feasibility and complementarity}\label{sec:contact}

\begin{proof}[Proof of Lemma~\ref{lem:contact}]
For each exceptional $U$, $|f_{\rm P}|\le\epsilon=R^{-100T}$ by
\eqref{eq:precision}. Primes denote the choices at $U'$.

\setlength{\abovedisplayskip}{4pt plus 2pt minus 2pt}
\setlength{\belowdisplayskip}{4pt plus 2pt minus 2pt}
\noindent A maximizer $x$ in \eqref{eq:fP} satisfies
$Z:=\A_U^*(x)+\epsilon I\succeq0$ and $b^\top x\le\epsilon$.
With $a_+:=\max\{a,0\}$, homogeneity gives
\begin{equation}\label{eq:primal-minimax}
 \epsilon\ge(f_{\rm P})_+
 =\max_{\|z\|_\infty\le1}
       \min_{\substack{Y\succeq0,\ u\ge0\\\tr Y+u=1}}z^\top(\A_U(Y)-ub)
 =\min_{\substack{Y\succeq0,\ u\ge0\\\tr Y+u=1}}\|\A_U(Y)-ub\|_1 .
\end{equation}
Indeed, minimizing first over $Y$ gives
$(1-u)\lambda_{\min}(\A_U^*(z))-ub^\top z$, whose minimum over
$0\le u\le1$ is the minimum in \eqref{eq:fP}.
Extending the maximum to the full box takes the positive part.
Sion's minimax theorem~\cite[Theorem~3.4]{sion} gives the second equality
since the objective is bilinear on compact convex sets.
For a minimizer $(Y,u)$ in \eqref{eq:primal-minimax},
$Z'=\A_{U'}^*(x')+\epsilon I$ and $\|x'\|_\infty=1$ give
\begin{equation}\label{eq:primal-product}
 (x')^\top(\A_U-\A_{U'})(Y)+\underbrace{\langle Z',Y\rangle}_{\ge0}
 =\underbrace{(x')^\top(\A_U(Y)-ub)}_{\le\epsilon}
  +\underbrace{ub^\top x'}_{\le u\epsilon}
  +\underbrace{\epsilon\tr Y}_{=(1-u)\epsilon}
 \le2\epsilon .
\end{equation}
Taking $U'=U$ in \eqref{eq:primal-product} gives $\langle Z,Y\rangle\le2\epsilon$.
By \eqref{eq:input-norms},
$\|Z\|_{\rm op}\le\sum_i\|A_i\|_{\rm op}+\epsilon\le2^{O(N)}$.
Since $\|Y\|_{\rm op}\le\tr Y\le1$,
\begin{equation}\label{eq:product}
 \|ZY\|^2=\tr(Z^2Y^2)
 \le\|Z\|_{\rm op}\tr(ZY^2)
 \le\underbrace{\|Z\|_{\rm op}}_{\le2^{O(N)}}
 \underbrace{\|Y\|_{\rm op}}_{\le1}
 \underbrace{\langle Z,Y\rangle}_{\le2\epsilon}
 \le2^{O(N)}\epsilon .
\end{equation}

\noindent\emph{Normalization.}
Here $\|x\|_\infty=1$. Since $b\ne0$, choose $i$ with
$|b_i|=\|b\|_\infty\ge2^{-N}$. By \eqref{eq:primal-minimax} and
\eqref{eq:input-norms},
\begin{equation}\label{eq:primal-normalization}
 \begin{aligned}
 (1-\tr Y)|b_i|=u|b_i|
 &\le|\langle A_i,Y\rangle|+\epsilon
 \le\|A_i\|_{\rm op}\tr Y+\epsilon,\\
 \max_jY_{jj}\ge\frac{\tr Y}{n}
 &\ge\frac{|b_i|-\epsilon}{n(|b_i|+\|A_i\|_{\rm op})}
 \ge 2^{-O(N)}>R^{-1/100}.
 \end{aligned}
\end{equation}
By \eqref{eq:precision}, $R^{1/100}$ dominates any fixed product of
the norms in \eqref{eq:input-norms}, $W^{O(n^6)}$ and $n^{O(n^6)}$
for large $n$. Divide $(Y,u)$ by $\max_jY_{jj}$. By
\eqref{eq:primal-normalization}, the scaling factor is below $R^{1/100}$.
Thus \eqref{eq:product} and \eqref{eq:primal-product} bound the residual
in \eqref{eq:contact} and the left side of \eqref{eq:cross} by
$R^2\sqrt\epsilon\le R^{-20T}$ and $2R^{1/100}\epsilon\le R^{-10T}$,
respectively.
\end{proof}

\section{Auxiliary estimates for the two tests}\label{sec:lattice}

\subsection{Rational subspaces and short vectors}\label{sec:matrix-lattice}
Throughout this appendix $W\ge n^{C_0}$ with $C_0$ sufficiently large.
For lattice calculations, use
\[
 \coef:\mathbb S^n\to\R^d,\qquad
 \coef(Y):=\bigl((Y_{jj})_{j=1}^n,(2Y_{jk})_{j<k}\bigr).
\]
This is an isometry for \eqref{eq:matrix-lattice} with
$\coef(\mathcal L)=\Z^d$. It preserves rationality and height by
\eqref{eq:lattice-height} and \eqref{eq:coefficients}. For $M\in\mathbb S^n$,
let $z$ list the same entries of $M$ without doubling. Then
\[
 \langle M,Y\rangle=z^\top\coef(Y),\qquad
 M\in E^\perp\ \Longleftrightarrow\ z\in\coef(E)^\perp,
\]
where $E^\perp$ uses the trace inner product.

For rational $E\subseteq\R^p$, the height in \eqref{eq:lattice-height}
satisfies
\begin{equation}\label{eq:complementary-height}
 \det(E^\perp)=\det E .
\end{equation}
Indeed, the exterior product of a lattice basis of $E\cap\Z^p$ is
primitive by saturation. The Hodge star permutes its coordinates up
to signs and preserves its norm, giving the primitive exterior product
for $E^\perp$ up to sign.

For a lattice $K$, write $\mu(K)$ for its covering radius in its span
and define its dual lattice by
\begin{equation}\label{eq:dual-lattice}
 K^*:=\{u\in\operatorname{span}K:u^\top v\in\Z\ \text{for all }v\in K\}.
\end{equation}
For $0\ne u\in K^*$, write $u^\top K=h\Z$ with $h$ a positive integer.
Decomposing $K$ into layers perpendicular to $u$ gives
\begin{equation}\label{eq:layer}
 \det K=\det(K\cap u^\perp)\underbrace{\frac h{\|u\|}}_{\text{layer spacing}}
 \quad\Longrightarrow\quad
 \det(K\cap u^\perp)=\det K\,\|u\|/h\le\det K\,\|u\|.
\end{equation}

\subsubsection*{Covering and separation.}
Given a lattice $K\subseteq\R^p$ and $t>0$, start with $L:=\{0\}$.
While some $v\in K$ satisfies $0<\dist(v,\operatorname{span}L)<t$,
replace $L$ by $K\cap(\operatorname{span}L+\R v)$.
Each step adds one dimension and increases the covering radius by at
most $t/2$. Indeed, subtract an integer multiple of $v$ to bring the
new component within $t/2$ of zero, then round in the old span. Hence
\begin{equation}\label{eq:cover-separate}
 \mu(L)\le pt/2,\qquad
 \dist(v,\operatorname{span}L)\ge t\quad(v\in K\setminus L).
\end{equation}

\begin{lemma}[Short integer vectors]\label{lem:short}
Let $E$ attain a minimum in \eqref{eq:profile}.
Set $(G,p):=(E,m)$ in \eqref{eq:profile-x} and
$(G,p):=(\coef(E),d)$ in \eqref{eq:profile-Y}.
In both cases $G\subseteq\R^p$, $\dim G=e$ and $\det G=\det E$.
\begin{enumerate}
\item $G\cap\Z^p$ has a basis $l_1,\ldots,l_e$ with
$\prod_i\|l_i\|\le n^{O(e)}\det G$.
\item If $e<p$, there is a matrix $B$ satisfying
\begin{subequations}\label{eq:basis-bounds}
\begin{equation}\label{eq:B-bounds}
 B\in\Z^{p\times(p-e)},\quad \operatorname{range}(B)=G^\perp,\quad
 \max_{1\le j\le p-e}\|B_{:,j}\|_2\le W^{0.08},\quad \sigma_{\min}(B)\ge1.
\end{equation}
\item In \eqref{eq:profile-Y}, $E\cap\mathcal L$ has a basis $Q_1,\ldots,Q_e$
with $\prod_j\|Q_j\|_{\rm c}\le n^{O(e)}\det E$. For $e<d$, the trace
orthogonal complement $E^\perp$ has a basis of symmetric integer matrices
$B_1,\ldots,B_{d-e}$ satisfying
\begin{equation}\label{eq:matrix-basis}
 \max_{a,b,k}|(B_k)_{ab}|\le W^{0.08},\qquad
 \Big\|\sum_{k=1}^{d-e}z_kB_k\Big\|\ge\|z\|\quad(z\in\R^{d-e}).
\end{equation}
\end{subequations}
\end{enumerate}
\end{lemma}
\begin{proof}
For any rational $G$, choose independent lattice vectors of successive
minimum lengths $\lambda_i$. In each successive span take a generator
modulo the preceding saturated lattice. Its orthogonal component has
length at most $\lambda_i$. Rounding in the preceding vectors reduces
its parallel component to length at most $e\lambda_i$.
The resulting generators $l_i$ form a basis, so Minkowski's second
theorem for the Euclidean ball gives
\[
 \prod_i\|l_i\|\le(e+1)^e\prod_i\lambda_i
 \le(e+1)^e(O(\sqrt e))^e\det G\le n^{O(e)}\det G .
\]

For \eqref{eq:B-bounds} take $K:=G^\perp\cap\Z^p$ and $t:=W^{0.04}$
in \eqref{eq:cover-separate}. If $L\ne K$, project $K$ onto
$G':=(\operatorname{span}L)^\perp$. The projected lattice has rank
$h:=\dim K-\dim L>0$ and determinant $\det K/\det L$ by extending
a basis of $L=K\cap\operatorname{span}L$ to one of $K$.
By \eqref{eq:cover-separate} its shortest length is at least $t$.
Packing balls of radius $t/2$, each containing a cube of side $t/\sqrt h$,
gives, by \eqref{eq:complementary-height},
\[
 \frac{\det G}{\det G'}=\frac{\det K}{\det L}
 \ge (t/\sqrt h)^h>W^{0.03h}.
\]
Now $G'\supseteq G$ and $\dim G'=e+h$, but
$\log_W\det G'+0.03(e+h)<\log_W\det G+0.03e$,
contradicting minimality in \eqref{eq:profile}. Indeed, the larger
subspace $G'$ in \eqref{eq:profile-x} or $\coef^{-1}(G')$ in
\eqref{eq:profile-Y} is still admissible.

Thus $L=K$ and $\mu(K)\le pW^{0.04}/2$. Let the columns of $Q$ be an
orthonormal basis of $G^\perp$. Rounding each column of $W^{0.06}Q$
to a nearest point of $K$ gives $B$ with
$\|B-W^{0.06}Q\|\le\sqrt p\,\mu(K)\le W^{0.06}/2$.
Its singular values lie in $[W^{0.06}/2,3W^{0.06}/2]$, proving
\eqref{eq:B-bounds}.

For the matrix case take $Q_j:=\coef^{-1}(l_j)$. Use $B_{:,k}$ as the
undoubled upper triangle of $B_k$. The trace identity above gives
$\operatorname{span}\{B_1,\ldots,B_{d-e}\}=E^\perp$, and
\eqref{eq:B-bounds} gives the entry bound in \eqref{eq:matrix-basis} and
$\|\sum_k z_kB_k\|\ge\|Bz\|\ge\|z\|$.
\end{proof}

\subsection{Independent perturbations for the two tests}\label{sec:separate}

Fix a minimizing subspace $E$ in Case~2 or~3 of Lemma~\ref{lem:cases}.
Since $0.03e\le\beta<\xi m$ in \eqref{eq:low-cost} and $\xi<0.03$, we have $e<m$.
Choose $B$ in Case~2 or $B_1,\ldots,B_{d-e}$ in Case~3 by
\eqref{eq:basis-bounds}, using only $E$.
Draw $V$ and $P$ with mutually independent entries up to symmetry.
The $V_i$ and, in Case~2, the $P_k$ belong to $\mathbb S^n$.
\begin{subequations}\label{eq:aux-grids}
\begin{itemize}[nosep,leftmargin=*]
\item \begin{minipage}[c]{\linewidth}
\setlength{\abovedisplayskip}{0pt}\setlength{\belowdisplayskip}{0pt}
\begin{flalign}\label{eq:V-grid}
 &V:=(V_1,\ldots,V_m),\qquad
 (V_i)_{ab}\sim\operatorname{Unif}\{-\lceil\sqrt W\rceil,\ldots,W-1+\lceil\sqrt W\rceil\}.
 &&
\end{flalign}
\end{minipage}
\item \begin{minipage}[c]{\linewidth}
\setlength{\abovedisplayskip}{0pt}\setlength{\belowdisplayskip}{0pt}
\begin{flalign}\label{eq:P-grid}
 &P:=\left\{\begin{array}{lll}
 (P_1,\ldots,P_{m-e}), & (P_k)_{ab}\sim\operatorname{Unif}\{0,\ldots,\lfloor W^{0.30}\rfloor-1\},
 & \text{Case 2},\\[2pt]
 (P_{ik})_{m\times(d-e)}, & P_{ik}\sim\operatorname{Unif}\{0,\ldots,\lfloor W^{0.30}\rfloor-1\},
 & \text{Case 3}.
 \end{array}\right.
 &&
\end{flalign}
\end{minipage}
\end{itemize}
\end{subequations}

\begin{lemma}\label{lem:split}
For the auxiliary perturbations $\widehat U$ in \eqref{eq:split-x}
and \eqref{eq:split-Y}, respectively,
\begin{equation}\label{eq:unchanged}
 \begin{aligned}
  \text{Case 2}\quad &\A_{\widehat U}^*(x_0)=\A_V^*(x_0) &&(x_0\in E),\\
  \text{Case 3}\quad &\A_{\widehat U}(Y_0)=\A_V(Y_0) &&(Y_0\in E).
 \end{aligned}
\end{equation}
For every set $\mathcal U$ of perturbations,
\begin{equation}\label{eq:grid-comparison}
 \Pr\{U\in\mathcal U\}\le
 \left(1+\frac{2\lceil\sqrt W\rceil}{W}\right)^{md}
 \Pr\{\widehat U\in\mathcal U\}\le2\Pr\{\widehat U\in\mathcal U\}.
\end{equation}
\end{lemma}

\begin{proof}
By Lemma~\ref{lem:short}, $B^\top x_0=0$ in Case~2 and
$\langle B_k,Y_0\rangle=0$ for every $k$ in Case~3. Substituting
in \eqref{eq:split-x} and \eqref{eq:split-Y} gives \eqref{eq:unchanged}.

For \eqref{eq:grid-comparison}, fix $P$. By \eqref{eq:aux-grids} and
\eqref{eq:basis-bounds}, each entry of $\widehat U-V$ is a fixed integer
of magnitude at most $n^2W^{0.08}W^{0.30}\le\sqrt W$.
In the $md$ upper triangular coordinates, the grids in
\eqref{eq:grid} and \eqref{eq:V-grid} therefore satisfy
\[
 \underbrace{\{0,\ldots,W-1\}^{md}}_{\text{original grid of }U}
 \ \subseteq\
 \underbrace{\{-\lceil\sqrt W\rceil,\ldots,W-1+\lceil\sqrt W\rceil\}^{md}}_{\text{enlarged grid of }V}
 +\underbrace{(\widehat U-V)}_{\text{fixed shift}} .
\]
Since $V$ is independent of $P$, the conditional law of $\widehat U$ given
$P$ is uniform on the translated grid on the right. Counting only points
in the original grid gives
\[
 \Pr\{\widehat U\in\mathcal U\mid P\}
 \ge\frac{|\mathcal U\cap\{0,\ldots,W-1\}^{md}|}
 {(W+2\lceil\sqrt W\rceil)^{md}}
 =\left(1+\frac{2\lceil\sqrt W\rceil}{W}\right)^{-md}\Pr\{U\in\mathcal U\}.
\]
Averaging over $P$ and using $(1+2\lceil\sqrt W\rceil/W)^{md}
\le\exp(4n^4/\sqrt W)\le2$ for $W\ge n^{C_0}$ and large $C_0$ gives \eqref{eq:grid-comparison}.
\end{proof}

\subsection{The probability of a short interval}

For an arbitrary vector $v\in\R^p$, write
\[
 F_v(s):=\min_{\substack{E\subseteq\R^p\ {\rm rational}\\\dist(v,E)\le R^{-s}}}
         \bigl(\log_W\det E+0.03\dim E\bigr).
\]
For $v=x$ this is \eqref{eq:profile-x}. The isometry $\coef$ in
Appendix~\ref{sec:matrix-lattice} preserves heights and gives
$F_{\coef(Y)}(s)=F_Y(s)$ in \eqref{eq:profile-Y}.

\begin{lemma}[An interval estimate]\label{lem:interval}
Let $z'\in\Z^p$, $p\le n^2$, be uniform on a product of integer
intervals of common size $W^{1/4}\le H\le2W$. For $2\le s\le T$
and $v\in\R^p$ with $1\le\|v\|\le2n^2$,
\[
 \sup_{\gamma\in\R}\Pr\{|(z')^\top v-\gamma|\le R^{-s}\}
 \le W^{-F_v(s-1)-0.06}.
\]
\end{lemma}
\begin{proof}
Fix $\gamma$ and let $\mathcal S$ be the grid points in the event.
Assume $\mathcal S\ne\varnothing$ and set
$V:=\operatorname{span}(\mathcal S-\mathcal S)$.
If $V\ne0$, choose a basis of $V$ from $\mathcal S-\mathcal S$ as
the columns of $Q$. Since $|Q_{ij}|\le2W$, $\|Q^\top v\|_\infty\le2R^{-s}$
and $\det(Q^\top Q)$ is a positive integer, Cramer's rule gives
\begin{equation}\label{eq:interval-distance}
 \dist(v,V^\perp)=\|Q(Q^\top Q)^{-1}Q^\top v\|
 \le(nW)^{O(n^2)}R^{-s}\le R^{-s+1}.
\end{equation}
The last inequality uses \eqref{eq:precision} and $W\le2^N$.
For $V=0$ the distance is zero.

Apply \eqref{eq:cover-separate} to $V\cap\Z^p$ with $t:=W^{0.14}$.
Set $E:=(\operatorname{span}L)^\perp$ and $j:=\dim E$.
Since $E\supseteq V^\perp$, \eqref{eq:interval-distance} makes $E$
admissible for $F_v(s-1)$. Thus $j\ge1$ since $\|v\|\ge1$,
and $F_v(s-1)\le\log_W\det E+0.03j$.

\subsubsection*{Constructing the translations.}
Let the rows of $B$ form a basis of $E\cap\Z^p$. They extend to a basis
of $\Z^p$ by saturation, so $B\Z^p=\Z^j$. Choose $j$ columns forming a
matrix $M$ of largest absolute determinant. By Cauchy--Binet and
\eqref{eq:lattice-height},
$|\det M|\ge\det E/\sqrt{\binom pj}$. Put $q:=\lfloor t/\sqrt p\rfloor$.
The parallelepiped $M[0,q)^j$ contains $q^j|\det M|$ integer points,
one per coset of $qM\Z^j$ in $\Z^j$.

Write each point as $Br=Bw$ with $r\in[0,q)^p$ supported on the chosen
columns and $w\in\Z^p$. Since $w-r\in\operatorname{span}L$, subtract
a vector of $L$ from $w$ to obtain $\|w-r\|\le\mu(L)\le pt/2$.
Choose one such $w$ per point. If $\mathcal S+w$ and $\mathcal S+w'$
intersect, then $w-w'\in V\cap\Z^p$ and
\[
 \dist(w-w',\operatorname{span}L)\le\|r-r'\|<\sqrt p\,q\le t.
\]
By \eqref{eq:cover-separate}, $w-w'\in L$, so $Bw=Bw'$.
The translates are therefore disjoint. Since $\|w\|\le\sqrt p\,q+pt/2$,
they lie in a box of side $H+O(pt)$. Hence
\[
 q^j|\det M|\,|\mathcal S|\le (H+O(pt))^p\le 2H^p
 \qquad(H\ge W^{1/4},\ p\le n^2).
\]
Consequently
\[
 \frac{|\mathcal S|}{H^p}\le \frac{2}{q^j|\det M|}
 \le\frac{2}{\det E}\left(\frac{\sqrt p}{q}\right)^j
 \le W^{-F_v(s-1)-0.06},
\]
using $q/\sqrt p\ge2W^{0.09}$ and $0.09j\ge0.03j+0.06$ for $j\ge1$.
\end{proof}

\subsubsection*{Application to the two tests.}
For fixed $x\in\R^m$ and $Y\in\mathbb S^n$ satisfying
\eqref{eq:profile-range}, let $z'\in\Z^m$ and $M'\in\mathbb S^n$ have
independent entries up to symmetry, each uniform on an integer interval
of common size $W^{1/4}\le H\le2W$. This includes the grids in
\eqref{eq:aux-grids}. Applying Lemma~\ref{lem:interval} to $x$ and
$\coef(Y)$ gives the Littlewood--Offord bounds (cf.~\cite{rv}) for
$2\le s\le T$,
\begin{subequations}\label{eq:profile-probability}
\begin{align}
 \sup_{\gamma\in\R}\Pr_{z'}\{|(z')^\top x-\gamma|\le R^{-s}\}
 &\le W^{-F_x(s-1)-0.06},\label{eq:profile-probability-x}\\
 \sup_{\gamma\in\R}\Pr_{M'}\{|\langle M',Y\rangle-\gamma|\le R^{-s}\}
 &\le W^{-F_Y(s-1)-0.06}.\label{eq:profile-probability-Y}
\end{align}
\end{subequations}

\subsection{Pivoted elimination}\label{sec:elimination}
At a positive pivot $S_{ii}=\max_k S_{kk}$ of a positive semidefinite
Schur complement $S$,
\[
 |S_{ki}|\le\sqrt{S_{ii}S_{kk}}\le S_{ii},\qquad
 0\le S_{kk}-S_{ki}^2/S_{ii}\le S_{ii}.
\]
Thus every multiplier has modulus at most one, the pivots are
nonincreasing, and the next pivot bounds every remaining entry in modulus.

After $j$ pivots of size at least $\eta>0$, write the leading and
upper right blocks as $P=L_0\Delta L_0^\top$, $Q=L_0\Delta L_1^\top$
with $L_0$ unit lower triangular and $\Delta$ diagonal.
Forward substitution bounds the entries of $L_0^{-1}$ by $2^n$. Hence
\begin{equation}\label{eq:pivot-inverse}
 \begin{gathered}
 \|L_0\|\le n,\quad \|L_0^{-1}\|\le n2^n,\quad
 \|P^{-1}\|\le n^2 4^n/\eta,\\
 \|P^{-1}Q\|=\|L_0^{-\top}L_1^\top\|\le n^2 2^n .
 \end{gathered}
\end{equation}

\subsubsection*{Approximate complementarity.}
Let $M\succ0$ and $G=G^\top$ satisfy $\|MG\|\le R^{-A+3}$.
Use $(M,G)=(Z_*,Y)$ in \eqref{eq:zx} and $(M,G)=(H,S_*)$ in
\eqref{eq:ypivotSH}, where $\|HS_*\|=\|S_*H\|$ by symmetry. In largest-diagonal pivot order,
write $M=L_M\Delta L_M^\top$ with $L_M$ unit lower triangular.
Then
\begin{equation}\label{eq:pivot-identity}
 \Delta(L_M^\top G L_M)=L_M^{-1}(MG)L_M .
\end{equation}
Stop when the next pivot, before taking a square root, is at most
$R^{-s}$. All remaining Schur complement entries have modulus at most
$R^{-s}$ by the pivot rule. For each preceding pivot,
\eqref{eq:pivot-identity} and \eqref{eq:pivot-inverse} give
\[
 |(L_M^\top G L_M)_{jk}|
 \le\underbrace{\Delta_{jj}^{-1}}_{<R^s}
    \underbrace{\|L_M^{-1}\|\,\|L_M\|}_{\le n^2 2^n\le R}
    \underbrace{\|MG\|}_{\le R^{-A+3}}
 \le R^{-(A-s)+4}.
\]

\subsection{Choice of precisions and probability bounds}\label{sec:precisions}

\subsubsection*{The cost at coarser precisions.}
Recall $F(s)=\min\{F_x(s),F_Y(s)\}$ and $\beta=F(A)$ from
\eqref{eq:choice}--\eqref{eq:low-cost}. Comparing $A$ with $T$ gives
\[
 \frac{(0.03)^8}{A}\le\frac{\beta^8 n^{\beta/(\xi m)}}{A}
 \le\frac{F(T)^8 n^{F(T)/(\xi m)}}{T}<\frac{(\xi m)^8 n}{T},
\]
since $\beta\ge 0.03$ by \eqref{eq:profile-range} and $F(T)<\xi m$ in
Cases~2 and~3. Hence
\begin{equation}\label{eq:choice-size}
 A\ge\frac{T}{n}\left(\frac{0.03}{\xi m}\right)^8\ge n^{100},
 \qquad T=n^{160},\quad m<n^2 .
\end{equation}
For each integer $1\le s\le A$, monotonicity gives $F(s)\le\beta$.
Comparing $A$ with $s$ in \eqref{eq:choice} yields
\[
 \underbrace{\left(\frac{\beta}{F(s)}\right)^8}_{\ge1}
 \underbrace{n^{(\beta-F(s))/(\xi m)}}_{\ge1}\le\frac As .
\]
Bounding each factor by $A/s$ gives
\begin{equation}\label{eq:both}
 F(s)\ge\beta(s/A)^{1/8},\qquad
 \beta-F(s)\le\xi m\log_n(A/s).
\end{equation}
Both bounds hold for $F_x(s)$ and $F_Y(s)$ since each is at least $F(s)$.
In particular, for $1\le s<A$,
\[
 F_x(s)+F_Y(A-s)
 \ge\beta\bigl((s/A)^{1/8}+(1-s/A)^{1/8}\bigr)\ge\beta .
\]

\subsubsection*{Choice of precisions.}
Set
\[
 u_0:=0,\qquad u_1:=4^{-2^{\lceil\log_2(4\log_2 m)\rceil}},\qquad
 u_{i+1}:=\sqrt{u_i}\quad(0<u_i<1/4).
\]
After $1/4$, append $1-u_i$ in reverse order, ending at
$u_L=1$. Then $m^{-16}\le u_1\le m^{-8}$, $L=O(1+\log\log m)$,
and the smallest gap is $u_1$. Define
\begin{equation}\label{eq:stages}
 s_i:=\lfloor Au_i\rfloor\quad(0\le i<L),\qquad s_L:=A-100.
\end{equation}
By \eqref{eq:choice-size}, $m<n^2$ and the minimum gap $u_1$,
\[
 s_{i+1}-s_i\ge Au_1-101\ge Am^{-16}-101\ge n^{68}-101>n^{10}.
\]
In particular $100\le s_i\le A-100$ for $1\le i\le L$.

\begin{lemma}[Paired probability bounds]\label{lem:paired}
For the draws in \eqref{eq:profile-probability-x}--\eqref{eq:profile-probability-Y}, the exponents
in \eqref{eq:x-order} give the following bounds for every $\gamma\in\R$
and $1\le i\le L$.
\begin{equation}\label{eq:exponents}
\begin{gathered}
 \phi_i=\beta u_i^{1/8}+0.04,\qquad
 \psi_i=\beta(1-u_i)^{1/8}+0.04,\\[3pt]
 \begin{array}{lcc}
 \toprule
 \text{Probability} & r=R^{-s_i+40} & r=R^{-A+s_i+40}\\
 \midrule
 \Pr_{z'}\{|(z')^\top x-\gamma|\le r\} & \le W^{-\phi_i} & \le W^{-\psi_i}\\
 \Pr_{M'}\{|\langle M',Y\rangle-\gamma|\le r\} & \le W^{-\phi_i} & \le W^{-\psi_i}\\
 \bottomrule
 \end{array}
\end{gathered}
\end{equation}
With $\phi_0:=0$, for $0\le i<L$,
\begin{align}
 \phi_L&\ge\beta+0.03,\qquad \phi_i+\psi_{i+1}\ge\beta+0.03,
    \label{eq:pay}\\
 \psi_{i+1}&\ge\beta(1-u_i^{1/8})+0.03.\label{eq:extrapay}
\end{align}
\end{lemma}

\begin{proof}
Apply \eqref{eq:profile-probability} at $s_i-40$ and $A-s_i-40$,
using $F_x,F_Y\ge F$.
By \eqref{eq:stages}, $|s_i-Au_i|\le100$. Using \eqref{eq:both} and
$|a_1^{1/8}-a_2^{1/8}|\le|a_1-a_2|^{1/8}$ for $a_1,a_2\ge0$ gives
\[
 \begin{aligned}
 F(s_i-41)+0.06
 &\ge\beta u_i^{1/8}+0.06-\beta(141/A)^{1/8}\ge\phi_i,\\
 F(A-s_i-41)+0.06
 &\ge\beta(1-u_i)^{1/8}+0.06-\beta(141/A)^{1/8}\ge\psi_i .
 \end{aligned}
\]
Here $\beta(141/A)^{1/8}<0.001$ by \eqref{eq:choice-size} and $\beta<m<n^2$.
This proves \eqref{eq:exponents}.

For $1\le i\le L-2$, $u_i^{1/8}+(1-u_{i+1})^{1/8}\ge1$.
On the left half use $u_i^{1/8}\ge\sqrt{u_i}=u_{i+1}$ and
$(1-u_{i+1})^{1/8}\ge1-u_{i+1}$. The middle pair gives $2(1/4)^{1/8}>1$,
and the right half follows by reflection. At either endpoint the
sum is $(1-u_1)^{1/8}\ge1-u_1$. Thus, by \eqref{eq:exponents},
\[
 \beta u_i^{1/8}+\psi_{i+1}
 \ge\beta+0.04-\underbrace{\beta u_1}_{\le m^{-7}}
 \ge\beta+0.03\qquad (0\le i<L),
\]
since $\beta\le m$ by \eqref{eq:low-cost}.
This gives \eqref{eq:extrapay}, and \eqref{eq:pay} follows from
$\phi_i\ge\beta u_i^{1/8}$ and $\phi_L=\beta+0.04$.
\end{proof}

\subsubsection*{Applying the bounds.}
In \eqref{eq:multi-event}, use the exponents in the orders
$\phi_1\le\cdots\le\phi_L$ and $\psi_L\le\cdots\le\psi_1$.
By \eqref{eq:low-cost} and $W\ge n^{C_0}$, both bounds
$W^{-\phi_i},W^{-\psi_i}$ lie in $[W^{-n^3},1/2]$ as required by
\eqref{eq:multi-scales}. Each application checks that $4\rho_i$ plus
the projection error is within the corresponding tolerance in \eqref{eq:exponents}.

\section{Estimates for the integer shifts}\label{sec:translation-proof}

\subsection{Projected lattices and the choice of directions}\label{sec:tr-directions}

After the minimum cost enlargement in Section~\ref{sec:shift-construct},
take $(E,p):=(E_x,m)$ or $(\coef(E_Y),d)$ using the isometry in
Appendix~\ref{sec:matrix-lattice}. Set $L:=E^\perp\cap\Z^p$ and let
$\Pi$ project onto $E^\perp$.

\subsubsection*{Projected lattice.}
We have $\Pi\Z^p\subseteq L^*$ by \eqref{eq:dual-lattice}.
For $u\in L^*$, extend a basis of $L$ to a basis of $\Z^p$ by saturation.
Extend $u^\top$ by zero on the added basis vectors. The resulting
integer-valued functional on $\Z^p$ has the form $z^\top$ for some
$z\in\Z^p$. Hence $u=\Pi z$ and $L^*=\Pi\Z^p$.

\subsubsection*{Cost of adding a direction.}
For $0\ne u\in\Pi\Z^p$, \eqref{eq:complementary-height} and
\eqref{eq:layer} give
$\det(E+\R u)=\det(L\cap u^\perp)\le\det E\,\|u\|$.
The dimension increases by one, and the cost in \eqref{eq:profile}
cannot decrease by the choice of $E$. Thus
\begin{equation}\label{eq:tr-cost}
 0\le\log_W\frac{\det(E+\R u)}{\det E}+0.03
 \le\log_W\|u\|+0.03 .
\end{equation}
In particular, the shortest nonzero vector satisfies
\begin{equation}\label{eq:tr-dual}
 \lambda_1(\Pi\Z^p)=\lambda_1(L^*)\ge W^{-0.03}=H^{-3}.
\end{equation}

\subsubsection*{The lists in \eqref{eq:tr-pivots}.}
Transference~\cite{transference} gives $\mu(L)\lambda_1(L^*)=O(p)$
for any Euclidean norm on $\operatorname{span}L$ and the corresponding
dual norm on $L^*$. In the original norm this gives
$\mu(L)\le\poly(n)H^3$ by \eqref{eq:tr-dual}.
Scale an orthonormal basis of $E^\perp$ by $4\sqrt p(1+\mu(L))$,
round to nearest points of $L$ and include both signs.
For each $z\in\R^p$ some signed basis vector pairs with $z$ to at least
$\|\Pi z\|/\sqrt p$. The corresponding rounded vector $e$ satisfies
\[
 e^\top z\ge
 \underbrace{4(1+\mu(L))\|\Pi z\|}_{\text{before rounding}}
 -\underbrace{\mu(L)\|\Pi z\|}_{\text{rounding error bound}}
 \ge\|\Pi z\| .
\]
This gives at most $2p$ vectors of norm at most $\poly(n)H^3$.
Apply the result to $x$ and $\coef(Y)$ and pull the second list back
by $\coef^{-1}$ to obtain \eqref{eq:tr-pivots}.

\subsection{Rounding to integer shifts}\label{sec:tr-round}

Fix a representative input in $\mathcal T_j$ from \eqref{eq:tr-step}.
On the two sides use $(\bar a,e)$ to denote its pair $(a,e)$ or
$(\coef(B),\coef(F))$ from \eqref{eq:tr-projections}. In the notation of
Appendix~\ref{sec:tr-directions}, $e\in L$, $e^\top\bar a=1$ and
$\|\bar a\|\le1$.

\subsubsection*{Choosing a basis.}

On $\operatorname{span}L$ use the Euclidean norm
\[
 \rho(v)^2:=H^{-58}\|v\|^2+q^2H^{-62}(\bar a^\top v)^2 .
\]
Suppose $0\ne u\in L^*$ has dual norm less than one.
The integer $h:=e^\top u$ satisfies
\[
 |h|\le\rho(e)\le H^{-29}\|e\|+qH^{-31}<q .
\]
For any unit vector $z\in\operatorname{span}L$ in the original norm,
$z-(\bar a^\top z)e$ is orthogonal to $\bar a$, so
\[
 |(u-h\bar a)^\top z|
 =|u^\top(z-(\bar a^\top z)e)|
 \le H^{-29}(1+\|e\|)<H^{-25}.
\]
Thus $\|u-h\bar a\|<H^{-25}$. For $h=0$ this contradicts
\eqref{eq:tr-dual}. For $h\ne0$ it contradicts the minimality of $q$
in \eqref{eq:tr-hit} at $|h|$.

Thus the covering radius in $\rho$ is $\poly(n)$ by transference.
The construction in Appendix~\ref{sec:tr-directions} gives lattice vectors
of $\rho$-norm at most $\poly(n)$ spanning $E^\perp$, since no nonzero
vector in $E^\perp$ is orthogonal to them all. Select real bases
$v_i\in\Z^m$ and $w_h\in\Z^d$ from the two lists. In the original norms,
\begin{equation}\label{eq:tr-factors}
 \|v_i\|,\|w_h\|\le\poly(n)H^{29},\qquad
 |a^\top v_i|,\ |\coef(B)^\top w_h|\le\poly(n)H^{31}/q .
\end{equation}
These bounds hold throughout group $j$. Indeed, by \eqref{eq:tr-grid}
either normalized point varies by at most $\poly(n)k$ within the group,
and $H^{29}k=H^{15}/q$.

\subsubsection*{Rounding the coefficients.}
List the undoubled upper triangles of a tuple as rows in the order of
$\coef$. The array acts on $\coef(Q)$ by \eqref{eq:shift-map}, and the
tuple norm is at most $\sqrt2$ times the array norm. The first two terms
in \eqref{eq:translation} give the array
\[
 H^{90}\big(c_j\coef(F)^\top-e\coef(G_j)^\top\big)
       +t_l e\coef(F)^\top .
\]
Its columns lie in $E_x^\perp$ and its rows in $\coef(E_Y)^\perp$.
Expand it in the basis $v_iw_h^\top$ and round every coefficient to a
nearest integer, once for each $(j,l)$. The resulting integer array
defines a shift $D_{j,l}$ by \eqref{eq:shift-def}.

Let $\Delta$ be the difference of the rounded and original arrays, so
$\Delta_{j,l}(Q)=\Delta\coef(Q)$. Each coefficient error has modulus
at most $1/2$. Applying \eqref{eq:tr-factors} gives
\begin{equation}\label{eq:tr-round-error}
 \begin{aligned}
 \|\Delta\|&\le\tfrac12\sum_{i,h}\|v_i\|\|w_h\|\le\poly(n)H^{58},\\
 \|\Delta^\top a\|,\ \|\Delta\coef(B)\|&\le\poly(n)H^{60}/q,\\
 |a^\top\Delta\coef(B)|&\le\tfrac12\sum_{i,h}|a^\top v_i|\,|w_h^\top\coef(B)|
 \le\poly(n)H^{62}/q^2 .
 \end{aligned}
\end{equation}
The last line proves \eqref{eq:tr-round-mixed} even if $a,B$ come
from different inputs of the group. The centers have bounded norms by
\eqref{eq:tr-projections} and \eqref{eq:tr-grid}. Using
\eqref{eq:tr-pivots} and \eqref{eq:tr-level} gives
\[
 \|D_{j,l}\|\le\sqrt2\,\poly(n)(H^{93}+H^{96}+H^{58})
 \le H^{97}=W^{0.97}.
\]

\subsection{Separating different groups}\label{sec:tr-error}

To prove \eqref{eq:tr-separate-bound} for $j\ne j'$, put
$b:=\coef(B)$, $c:=c_j$, $g:=\coef(G_j)$ and use primes for the
second input. Treat the first choice in \eqref{eq:tr-hit}.
For the second, exchange $(a,c)$ with $(b,g)$ and transpose the arrays.
This preserves $\delta$ in \eqref{eq:tr-separation} and the absolute
errors below.

\subsubsection*{Bounding the two errors.}
Represent the shifts as in Appendix~\ref{sec:tr-round}.
For any array $P$,
\[
 \begin{aligned}
 (a')^\top P b-a^\top P b'
 &=-(a-a')^\top P b+a^\top P(b-b')\\
 &=-(a-a')^\top P b'+(a')^\top P(b-b').
 \end{aligned}
\]
Apply the first line to $\Delta,S$ from group $j$ and the second to
$\Delta',S'$ from group $j'$, so each error is paired with its own group.
By \eqref{eq:shift-def} and \eqref{eq:tr-small},
\[
 \|Sb\|\le\sqrt d\,H^{98}k,\qquad
 \|S^\top a\|\le H^{98}r ,
\]
and likewise for $S',a',b'$. Thus \eqref{eq:tr-round-error} bounds the
total absolute error in \eqref{eq:tr-separation} by
\begin{equation}\label{eq:tr-errors}
 \poly(n)\Big[
 \underbrace{H^{60}(\|a-a'\|+\|b-b'\|)/q}_{\text{rounding}}
 +\underbrace{H^{98}(k\|a-a'\|+r\|b-b'\|)}_{\text{later shifts}}\Big].
\end{equation}

\subsubsection*{Separation of the centers.}
By \eqref{eq:tr-separation},
$\delta=(a-a')^\top(c-c')+(b-b')^\top(g-g')$.
If $c\ne c'$, then $\|c-c'\|\ge H^{-3}/q=H^{11}k$ by \eqref{eq:tr-dual}.
Since $\|(a-a')-(c-c')\|\le2r$,
$(a-a')^\top(c-c')\ge\|c-c'\|^2/2$. Otherwise $\|a-a'\|\le2r$.

Use the orthonormal coordinates of the cubes in
Section~\ref{sec:shift-construct}. If $g_i\ne g_i'$, the differences
$b_i-b_i'$ and $g_i-g_i'$ have the same sign. The discarded boundary
strips give $2k/H\le|b_i-b_i'|\le2|g_i-g_i'|$. Hence
\[
 (b_i-b_i')(g_i-g_i')\ge
 \max\{k^2/H,\ |b_i-b_i'|^2/2\}.
\]
If $g_i=g_i'$, then $|b_i-b_i'|\le k$. Since at least one center differs,
\begin{equation}\label{eq:tr-center-bounds}
 \delta\ge k^2/H,\qquad
 \begin{aligned}
 \|a-a'\|+\|b-b'\|&\le\poly(n)(k+\sqrt\delta),\\
 k\|a-a'\|+r\|b-b'\|&\le\poly(n)H^{-10}\delta .
 \end{aligned}
\end{equation}
For the last bound in \eqref{eq:tr-center-bounds},
$k\|a-a'\|\le3H^{-11}\delta$ if $c\ne c'$
and $k\|a-a'\|\le2kr$ otherwise. By \eqref{eq:tr-grid},
$kr,r\sqrt\delta\le H^{-10}\delta$.
Finally,
\[
 (k+\sqrt\delta)/q=H^{14}k(k+\sqrt\delta)\le2H^{15}\delta .
\]
Substituting in \eqref{eq:tr-errors} gives
$\poly(n)(H^{75}+H^{88})\delta$, proving \eqref{eq:tr-separate-bound}.

\section{Independent rows at several precisions}\label{sec:multi}

We bound the probability that one choice of parameters satisfies
several independent row equations (cf.~sample compression~\cite{compression}).
The parameters may depend on all the rows.

\begin{lemma}\label{lem:multi}
Let $n$ be sufficiently large, $1\le J\le n^2$, $L=O(\log\log n)$
and $W\ge2$. Let $Z_1,\ldots,Z_J$ be independent finitely supported
random rows. Suppose
\begin{equation}\label{eq:multi-scales}
 \rho_i>0,\quad \rho_{i+1}\le\rho_i/4,\qquad
 p_0:=1,\quad 1/2\ge p_1\ge\cdots\ge p_L\ge W^{-n^3}.
\end{equation}
At stage $i$ let $K_i\subset\R^{d_i}$ be compact, $d_1\le\cdots\le d_L$.
For each $j$ and each $z$ in the support of $Z_j$, let $R_{ij}(\theta,z)$ be
rational in $\theta$ with denominator nonzero on $K_i$. The domains and
residuals are deterministic.

At each stage mark at most $k$ parameters as \emph{distinguished}.
Define $K_i$ by $O(J(1+L)^{O(1)})$ weak polynomial inequalities and
at most $n^{O(1)}$ further inequalities in distinguished parameters alone.
All defining polynomials, numerators and denominators have degree
$n^{O(1)}$ in the distinguished parameters and total degree $O(1)$
in the others. For $i>1$ each $\theta\in K_i$ admits $\theta'\in K_{i-1}$ with
\begin{equation}\label{eq:multi-transfer}
 |R_{i-1,j}(\theta',z)-R_{ij}(\theta,z)|\le\eta\rho_{i-1}
 \quad\text{for all }j,z,\qquad \eta:=W^{-100n^4}.
\end{equation}
Let $Z'_j$ be an independent copy of $Z_j$. Consider the event that
some $\theta\in K_L$ satisfies, for $1\le j\le J$ and $1\le h\le L$,
\begin{equation}\label{eq:multi-event}
 \underbrace{|R_{Lj}(\theta,Z_j)|\le\rho_L}_{\text{sampled row}},\qquad
 \underbrace{\Pr_{Z'_j}\{|R_{Lj}(\theta,Z'_j)|\le4\rho_h\}\le p_h}
 _{\text{independent copy, with }\theta\text{ fixed}} .
\end{equation}
The probability that such a $\theta$ exists is at most
\begin{equation}\label{eq:multi-result}
 n^{O(kL)}\exp(O(JL^2))
 \prod_{i=1}^L(p_i/p_{i-1})^{(J-d_i)_+},
 \qquad a_+:=\max\{a,0\}.
\end{equation}
The constants depend only on the uniform bounds in the hypotheses.
The result also applies conditionally on data independent of the rows.
\end{lemma}

\subsubsection*{Counting excess equations.}
To obtain \eqref{eq:saving} from \eqref{eq:multi-result}, take
$k=e+1$ and $p_i=W^{-\alpha_i}$ with $\alpha_0:=0$.
The product in \eqref{eq:multi-result} is then $W^{-S}$ with
$S=\sum_i(\alpha_i-\alpha_{i-1})(J-d_i)_+$.
For the second equality in \eqref{eq:saving}, count $(J-d_i)_+$ by the indices
$1\le q\le J-d_i$. Since $d_i$ is nondecreasing, each inner sum telescopes,
\[
 S=\sum_{q=1}^J
 \underbrace{\sum_{i:\,q\le J-d_i}(\alpha_i-\alpha_{i-1})}
 _{\max\{\alpha_i:q\le J-d_i\}} .
\]
Losing at most $l$ equations per stage reduces $S$ by at most
$l\sum_i(\alpha_i-\alpha_{i-1})=l\alpha_L$.

\subsubsection*{A common box.}
The sets $K_i$ must be compact and independent of the sampled rows.
After fixing the discrete choices and the conditioning data, select
one solution for each successful tuple of rows. The grid is finite,
so all selected coordinates and reciprocal denominators are uniformly
bounded. Passing to a coarser stage deletes coordinates and preserves
denominators. Thus one box and one positive lower bound on denominator
magnitudes suffice at every stage. Lemma~\ref{lem:multi} is uniform
in these bounds.

\begin{proof}[Proof of Lemma~\ref{lem:multi}]
Draw $j$ uniformly from $\{1,\ldots,J\}$ and $z$ with law $Z_j$
given $j$. Independently draw $T'$ uniformly from
$\{2+r/M:r=0,1,\ldots,M\}$, where $M:=\lceil1/p_L\rceil$.
For $1\le h\le i\le L$ use the tests
\begin{equation}\label{eq:multi-tests}
 \underbrace{|R_{ij}(\theta,z)|\le(T'+(L-i)\eta)\rho_h}_{\text{upper test}},
 \qquad
 \underbrace{|R_{ij}(\theta,z)|\ge(T'-(L-i)\eta)\rho_h}_{\text{lower test}} .
\end{equation}
For fixed $\theta$, put $b_{ih}(\theta):=\Pr\{\text{lower test fails}\}$
over the draw $(j,z,T')$. Conditional on $j,z$, at most one value of
$T'$ passes both tests since $2L\eta<1/M$ by
\eqref{eq:multi-scales} and \eqref{eq:multi-transfer}. Thus
\begin{equation}\label{eq:multi-pass}
 \Pr\{\text{upper test passes}\}
 \le b_{ih}(\theta)+\underbrace{\Pr\{\text{both tests pass}\}}_{\le 1/(M+1)\le p_L\le p_h}
 \le b_{ih}(\theta)+p_h .
\end{equation}

For $i>1$ take $\theta'$ as in \eqref{eq:multi-transfer}.
If $h<i$, the residual changes by at most $\eta\rho_{i-1}\le\eta\rho_h$.
Thus the upper test persists at scale $h$ and
\begin{equation}\label{eq:multi-coarsen}
 b_{i-1,h}(\theta')\le b_{ih}(\theta)\qquad(1\le h<i).
\end{equation}
For $h=i$ the upper test persists at scale $i-1$, since
$(T'+(L-i)\eta)\rho_i+\eta\rho_{i-1}\le(T'+(L-i+1)\eta)\rho_{i-1}$
by \eqref{eq:multi-scales}.

\subsubsection*{The weight.}
For each $r$ in a list $I$ of at most $J$ rows, fix a scale
$h_r\in\{1,\ldots,i\}$ and draw $(j,z,T')$ independently as above.
With $M_h:=\lceil2J/p_h\rceil$, define
\begin{equation}\label{eq:multi-weight}
 P_i(I):=\mathbb E\sup_{\substack{\theta\in K_i\\
             \text{all listed upper tests pass}}}
 \prod_{h=1}^i(1-b_{ih}(\theta))^{iM_h},
 \qquad \sup\varnothing:=0 .
\end{equation}
For a list $I$ of $J$ rows at scale $L$, the sampled indices are distinct with
probability $J!/J^J\ge e^{-J}$, giving the original laws up to
permutation. On \eqref{eq:multi-event} the solution passes all upper
tests and $b_{Lh}(\theta)\le p_h$ since $T'\le3$. Its weight is at least
$\exp(-6JL^2)$ by $\log(1-p_h)\ge-2p_h$ and $M_hp_h\le3J$. Hence
\begin{equation}\label{eq:multi-initial}
 \Pr\{\text{\eqref{eq:multi-event} holds for some }\theta\in K_L\}
 \le \exp(J+6JL^2)P_L(I).
\end{equation}

\subsubsection*{Induction.}
For $B:=n^{O(k)}\exp(O(J\log(2L)))$ sufficiently large we claim
\begin{equation}\label{eq:multi-induction}
 P_i(I)\le B^i\prod_{r\in I}p_{h_r}
                 \prod_{a=1}^i(p_{a-1}/p_a)^{\min(d_a,J)}.
\end{equation}
At stage zero set all scales to zero and $P_0(I):=1$. For the initial
list of $J$ rows at scale $L$, \eqref{eq:multi-initial} and
\eqref{eq:multi-induction} give \eqref{eq:multi-result}, since
\[
 p_L^J\prod_{a=1}^L(p_{a-1}/p_a)^{\min(d_a,J)}
 =\prod_{a=1}^L(p_a/p_{a-1})^{(J-d_a)_+}.
\]

If $d_i\ge J$, replace each $h_r$ by $\min(h_r,i-1)$.
By \eqref{eq:multi-coarsen}, upper tests persist and the weight in
\eqref{eq:multi-weight} can only increase. In \eqref{eq:multi-induction}
the product over $I$ increases by at most $(p_{i-1}/p_i)^J$,
as required. For $i=1$ use $P_0=1$ directly.

\subsubsection*{Auxiliary rows for $d_i<J$.}
At each scale $h\le i$, add $iM_h$ independent rows with the lower
test in \eqref{eq:multi-tests}. For fixed $\theta$, the weight in
\eqref{eq:multi-weight} is the probability that all lower tests pass.
Hence $P_i(I)$ is at most the probability that some $\theta$ passes
both the listed and auxiliary tests.

If feasible, this system admits a solution specified by at most
$d_i$ rows with tight tests. Each selection determines at most
$n^{O(k)}\exp(O(J\log(2L)))$ candidates, as proved below.
Fix the indices of the selected rows, $I_0\subseteq I$ and $G$ among
the auxiliary rows. Expose only these rows and retain candidates
$\theta\in K_i$ with the selected tests tight.

At scale $h$, let $j_h$ count unselected listed rows and $g_h$ selected
auxiliary rows. By independence and \eqref{eq:multi-pass}, the conditional
probability that the remaining rows pass at a fixed candidate is at most
\begin{equation}\label{eq:multi-remaining}
 \prod_{h\le i}
 \underbrace{(b_{ih}(\theta)+p_h)^{j_h}}_{\text{listed rows}}
 \underbrace{(1-b_{ih}(\theta))^{iM_h-g_h}}_{\text{auxiliary rows}}
 \le \prod_{h\le i}p_h^{j_h}\prod_{h<i}(1-b_{ih}(\theta))^{(i-1)M_h}.
\end{equation}
Indeed, $M_h-g_h\ge2J/p_h-J\ge J/p_h$ and
\[
 (1+b_{ih}(\theta)/p_h)^{j_h}(1-b_{ih}(\theta))^{M_h-g_h}
 \le\exp\big((j_h-J)b_{ih}(\theta)/p_h\big)\le1.
\]
A tight lower test implies the upper test. The selected rows therefore
pass all upper tests at scales $\min(h,i-1)$ for $i>1$.
By \eqref{eq:multi-coarsen}, the product over $h<i$ in
\eqref{eq:multi-remaining} is bounded by the supremum in
\eqref{eq:multi-weight} for $I_0\cup G$ at stage $i-1$.
For $i=1$ this product is one.

Average over the selected rows and apply \eqref{eq:multi-induction}.
Since at most $d_i$ scales decrease from $i$ to $i-1$,
\[
 \Big(\prod_{h\le i}p_h^{j_h}\Big)P_{i-1}(I_0\cup G)
 \le B^{i-1}\prod_{r\in I}p_{h_r}\prod_{a=1}^i(p_{a-1}/p_a)^{\min(d_a,J)}
       \prod_{g\in G}p_{h_g}.
\]
There are at most $2^J$ choices of $I_0$. Summing over $G$ gives
\[
 \sum_{|G|\le J}\prod_{g\in G}p_{h_g}
 \le L^{2J}\prod_{h\le i}(1+p_h/L^2)^{iM_h}
 \le L^{2J}e^{3J},
\]
using $M_hp_h\le3J$ and $i\le L$. These costs and the candidate count
fit in one factor $B$, proving \eqref{eq:multi-induction}.

\subsubsection*{Counting candidates.}
The case $d_i=0$ is immediate. For a residual $F/H$ and threshold
$r>0$, the upper and lower tests on $K_i$ are respectively
\[
 F^2-r^2H^2\le0,\qquad r^2H^2-F^2\le0.
\]
Equality means the test is tight. The degree bounds at most double.

Add a ball containing $K_i$ in its interior. Relax each inequality
$g(\theta)\le0$ to $g(\theta)\le t\tau_g$ and minimize $u^\top \theta$ over the
resulting compact set when nonempty. Before sampling, choose generic
$u$ and separate generic $\tau_g>0$ for every inequality occurrence
and possible row value.

For $t=1/r$, $r=1,2,\ldots$, Sard's theorem applied to every
constraint subset gives independent active gradients. Thus at most
$d_i$ constraints are active, at most $k$ involving distinguished
parameters alone. For an active set of size $a$, the multiplier
rule at a minimizer gives
\begin{equation}\label{eq:multi-multipliers}
 \left((g_b(\theta))_{b=1}^a,\ \sum_{b=1}^a\lambda_b\nabla g_b(\theta)\right)
       =\left((t\tau_b)_{b=1}^a,\ u\right).
\end{equation}
Apply Sard's theorem to the square map in \eqref{eq:multi-multipliers}.
All real solutions are regular, hence isolated over $\mathbb C$.
The generic choices hold simultaneously since the row values and
index sets are finite and the sequence of $t$ is countable.

Of the $d_i+a\le2J$ variables, let $s\le k$ be distinguished.
Grouping the multipliers with the remaining variables gives bidegrees
at most $(n^{O(1)},O(1))$ in \eqref{eq:multi-multipliers}.
After bihomogenization the multihomogeneous B\'ezout bound
\cite[Theorem~5.1]{dms} gives at most
\[
 \binom{d_i+a}{s} n^{O(s)} \exp(O(d_i+a-s))\le n^{O(k)}\exp(O(J))
\]
regular solutions. For fixed selected rows, choosing at most $k$ of the
$n^{O(1)}$ extra domain inequalities and at most $J$ of the other
$O(J(1+L)^{O(1)})$ inequalities costs $n^{O(k)}\exp(O(J\log(2L)))$.

For each active set, list the solution vectors $\theta$ in a fixed
larger box, padding unused slots with a separate symbol. Before
sampling, choose a common convergent subsequence for all sets and
all possible selected row values. If the system is feasible, every
relaxation is feasible. Along a further subsequence the active set and
slot of a minimizer are fixed. By continuity the limit is feasible and
its selected tests are tight. Its list depends only on the selected rows.
\end{proof}

\section{Counting subspaces from the pivot columns}\label{sec:labels}

\begin{proof}[Proof of Lemma~\ref{lem:labels}]
Fix $A,e,\beta$ and the band sizes in Case~3. By \eqref{eq:low-cost} and
\eqref{eq:core}, $D=\det E$, $\beta=F_Y(A)=\log_W D+0.03e$ and the
core has $J$ positions.

\subsubsection*{Encoding a subspace.}
Set $V_E:=[\coef(Q_1)\ \cdots\ \coef(Q_e)]$ for the basis from
Section~\ref{sec:y-row}. Then $\coef(Y_0)=V_E\theta$ and the columns of
$V_E$ form a basis of $\coef(E)\cap\Z^d$.
Label each position $p=(j,k)$ by column $q_p$ of $V_E^\top$,
identifying $(j,k)$ with $(k,j)$. Choose an $e\times e$ submatrix $K$
of $V_E^\top$ maximizing $|\det K|$. Cramer's rule gives
\begin{equation}\label{eq:projection}
 q_p\in\mathcal Q:=K[-1,1]^e\cap\Z^e,\qquad
 q_p^\top\theta=
 \begin{cases}
 (Y_0)_{jj},&p=(j,j),\\
 2(Y_0)_{jk},&p=(j,k),\ j<k .
 \end{cases}
\end{equation}
The labels determine $V_E$, hence $E=\coef^{-1}(\operatorname{range}V_E)$.
By Lemma~\ref{lem:short}, the
row lengths of $K$ have product at most $n^{O(e)}D$. Counting as in
\eqref{eq:countx} gives $n^{O(e^2)}D^{O(e)}$ choices for $K$.
Reduction modulo $3K\Z^e$ is injective on $\mathcal Q$ since
$K^{-1}(q-q')\in[-2,2]^e$ for $q,q'\in\mathcal Q$. Counting residue
classes and applying Cauchy--Binet to \eqref{eq:lattice-height} yields
\begin{equation}\label{eq:labelball}
 |\mathcal Q|\le3^e|\det K|\le 3^eD\le W^\beta ,
\end{equation}
since $3\le W^{0.03}$ and $\beta=\log_W D+0.03e$.

\subsubsection*{Few labels in a short interval.}
For each $s_i$ in \eqref{eq:stages}, $1\le i\le L$, and each interval
$I$ of length $4R^{-s_i}$, we claim
\begin{equation}\label{eq:labelwindow}
 \mathcal S:=\{q\in\mathcal Q:q^\top\theta\in I\},\qquad
 |\mathcal S|\le W^{\beta-F_Y(s_i-1)},\qquad
 |\mathcal S|\le1\ \text{if }i=L .
\end{equation}
Since $F_Y(s_i-1)\le F_Y(A)=\beta$ in Case~3, assume
$|\mathcal S|\ge2$. Fix $q_0\in\mathcal S$. Among bases for
$\operatorname{span}(\mathcal S-q_0)$ drawn from $\mathcal S-q_0$,
choose the columns of $B$ to maximize volume. With
$h:=\operatorname{rank}B$, maximality gives $q-q_0=Bz$,
$z\in[-1,1]^h$ for each $q\in\mathcal S$. Since $Bz$ is integral,
$z$ belongs to the dual of $\Lambda:=B^\top\Z^e$.
Reduction modulo $3\Z^h$ is injective on these $z$, so
\begin{equation}\label{eq:label-index}
 |\mathcal S|\le[\Lambda^*:3\Z^h]=3^h\det\Lambda.
\end{equation}

Define $T_0:\coef(E)\to\R^h$ by $T_0(V_E\alpha):=B^\top\alpha$.
Then $E':=\coef^{-1}(\ker T_0)\subseteq E$ is rational of dimension
$e-h$ and $T_0(\coef(E)\cap\Z^d)=\Lambda$. Extend a lattice basis of
$\coef(E')\cap\Z^d$ by lifts of a basis of $\Lambda$.
Project the lifts orthogonally off $\coef(E')$. Since $T_0$ scales
their volume by the product of its nonzero singular values,
\begin{equation}\label{eq:label-volume}
 \det E'\,\det\Lambda=D\prod_{j=1}^h\sigma_j(T_0).
\end{equation}
By \eqref{eq:projection}, $K^{-1}B$ has entries of modulus at most two.
Since $T_0(V_E\alpha)=(K^{-1}B)^\top K^\top\alpha$, we have
\[
 \|T_0(V_E\alpha)\|
 \le\underbrace{\|K^{-1}B\|_{\rm op}}_{\le2\sqrt{eh}}
    \underbrace{\|K^\top\alpha\|}_{\le\|V_E\alpha\|},
 \qquad
 \sigma_h(T_0)\ge\frac{1}{D(2\sqrt{eh})^{h-1}},
\]
where the last bound uses \eqref{eq:label-volume} and
$\det E',\det\Lambda\ge1$. Each column of $B$ is a difference of labels
in $\mathcal S$, so $\|T_0(\coef(Y_0))\|_\infty=\|B^\top\theta\|_\infty\le4R^{-s_i}$.
By \eqref{eq:projection-Y} and $\coef(E')=\ker T_0$,
\begin{equation}\label{eq:label-distance}
 \dist_{\rm c}(Y,E')\le R^{-A}+
 \frac{\|T_0(\coef(Y_0))\|}{\sigma_h(T_0)}
 \le R^{-A}+4\sqrt h\,R^{-s_i}D(2\sqrt{eh})^{h-1}
 \le R^{-(s_i-1)} .
\end{equation}
Here $D\le W^{\xi m}$ and $n^{O(d)}W^{O(m)}<R^{1/4}$
by \eqref{eq:low-cost} and \eqref{eq:precision}.

By \eqref{eq:label-distance} and \eqref{eq:profile-Y},
$F_Y(s_i-1)\le\log_W\det E'+0.03(e-h)$.
Combining \eqref{eq:label-index} and \eqref{eq:label-volume} gives
\begin{equation}\label{eq:label-loss}
 |\mathcal S|\le\frac{D(6\sqrt{eh})^h}{\det E'}
 \le W^{\beta-F_Y(s_i-1)-0.025h},
\end{equation}
since $6\sqrt{eh}\le W^{0.005}$ and $0.03-0.005=0.025$.
At $i=L$, $s_L=A-100$ by \eqref{eq:stages}. By
\eqref{eq:both} and \eqref{eq:choice-size},
\[
 \beta-F_Y(A-101)\le\beta[1-(1-101/A)^{1/8}]<0.02.
\]
Thus $h\ge1$ would imply $|\mathcal S|<1$ in \eqref{eq:label-loss}.
This proves \eqref{eq:labelwindow}.

\subsubsection*{Predicting the remaining entries.}
There are at most $n!\le n^J$ pivot orders by \eqref{eq:core}.
Initially each list is $\mathcal Q$. Record the labels of band zero.
For $i=1,\ldots,L$, partition $H$ in \eqref{eq:ypivotH}
after the columns in bands $0,\ldots,i-1$. If positions remain,
\begin{equation}\label{eq:label-schur}
 H=\begin{pmatrix}P&Q\\Q^\top&H_{22}\end{pmatrix},\qquad
 (Y_0)_{22}=\underbrace{Q^\top P^{-1}Q-2R^{-A}I}_{\text{prediction}}
             +\underbrace{H_{22}-Q^\top P^{-1}Q}_{\text{error}}.
\end{equation}
The recorded labels determine $P,Q$ as affine functions of $\theta$.
The Schur complement is positive semidefinite with largest diagonal
at most $R^{-s_i}$ by Section~\ref{sec:ycount}. Thus each error entry has
modulus at most $R^{-s_i}$. For each remaining position $p$, let
$f_p(\theta)$ be the predicted entry, doubled off the diagonal as
in \eqref{eq:projection}. Retain exactly the labels from the previous
list satisfying
\begin{equation}\label{eq:labelprediction}
 |q^\top\theta-f_p(\theta)|\le2R^{-s_i}.
\end{equation}
The true label passes \eqref{eq:labelprediction}. For $i<L$ record
the labels of band $i$ from the refined lists. At $i=L$,
\eqref{eq:labelwindow} determines all labels outside the core.

\subsubsection*{Counting the lists as $\theta$ varies.}
Let $M_i$ be the largest list size at level $i$ over all realizations,
with $M_0:=|\mathcal Q|$ and $M_i:=1$ if no positions remain.
For bounds involving $F_Y$, take a realization attaining $M_i$.
Since $s_i-1\ge Au_i/2$ for $1\le i<L$, \eqref{eq:labelball},
\eqref{eq:labelwindow} and \eqref{eq:both} give
\begin{equation}\label{eq:label-list-sum}
 \sum_{i=0}^{L-1}\log_W M_i
 \le\beta+\xi m\sum_{i=1}^{L-1}\log_n(2/u_i)=O(\xi m).
\end{equation}
Indeed, on the first half of the list in Appendix~\ref{sec:precisions},
$\log(1/u_i)$ halves at each step from at most $16\log m$. On the
second half $\log_n(2/u_i)\le\log_n4$, and $L=O(1+\log\log m)$.

Fix the preceding lists and labels. Squaring \eqref{eq:labelprediction}
and clearing $(\det P)^2$ in \eqref{eq:label-schur} gives at most
$dM_{i-1}$ tests $g(\theta)\le0$ of degree $O(n)$. Choose one
representative per realized pattern in a common ball and take
$\delta>0$ below all positive test values at these representatives.
Every pattern is then realized with $g\le0$ for each pass and
$g\ge\delta$ for each failure.

Apply the candidate count in Appendix~\ref{sec:multi} with common
shifts and a common subsequence for all patterns. At most $e$ active
tests and their outcomes specify $n^{O(e)}$ candidates, since
\eqref{eq:multi-multipliers} has at most $2e$ variables and degree
$O(n)$. Each candidate gives at most one pattern. Thus the number
of refinements per preceding record is at most
\[
 n^{O(e)}\sum_{a=0}^e\binom{dM_{i-1}}a2^a
 \le(n^{O(1)}M_{i-1})^{O(e)} .
\]
By \eqref{eq:label-list-sum}, the total number of lists is at most
\begin{equation}\label{eq:label-refinements}
 \prod_{i=1}^L(n^{O(1)}M_{i-1})^{O(e)}\le n^{O(eL)}W^{O(e\xi m)}.
\end{equation}

\subsubsection*{Counting the recorded labels.}
By \eqref{eq:labelball}, each of the first $\min(m,J)$ core positions
has at most $3^eD$ choices. Each of the $j_i^+$ later positions in
band $i$ has at most $M_i$ choices by \eqref{eq:core}.
We have $\log_W M_0\le\beta$. For $1\le i<L$,
\begin{equation}\label{eq:label-band-bound}
 \log_W M_i\le\beta-F_Y(s_i-1)
 \le\beta(1-u_i^{1/8})+\beta(2/A)^{1/8}
 \le\beta(1-u_i^{1/8})+0.001
\end{equation}
by \eqref{eq:labelwindow}, \eqref{eq:both}, $s_i-1\ge Au_i-2$ in
\eqref{eq:stages} and $A\ge n^{100}$ in \eqref{eq:choice-size}.
By \eqref{eq:label-refinements}, the number of records is at most
\[
 \underbrace{n^{O(e^2)}D^{O(e)}}_{K}
 \underbrace{n^J}_{\text{pivot order}}
 \underbrace{n^{O(eL)}W^{O(e\xi m)}}_{\text{lists}}
 \underbrace{(3^eD)^{\min(m,J)}\prod_{i=0}^{L-1}M_i^{j_i^+}}_{\text{labels}} .
\]
Each record determines $E$, the pivot order and the bands.
Now \eqref{eq:label-band-bound}, $u_0=0$, $D\le W^{\xi m}$, $e<m$
and $L=O(m)$ give \eqref{eq:y-classes}.
\end{proof}

\section{Dual feasibility}\label{sec:dual}

We prove Theorem~\ref{thm:main} for \eqref{eq:D} under the same perturbation
\eqref{eq:grid}. If $A_0\succeq0$, take $x=0$. Henceforth $A_0\not\succeq0$.

\subsection{Sign and bit costs}

Following Freund and Vera~\cite[eqs.~(19) and~(31)]{fv}, define
\begin{equation}\label{eq:fD}
 f_{\rm D}:=\max_{t\ge0,\ \|(t,x)\|_\infty=1}
                  \lambda_{\min}(tA_0+\A^*(x)).
\end{equation}
Replacing $t+\|x\|_\infty=1$ by $\|(t,x)\|_\infty=1$ preserves the sign by
homogeneity. If $f_{\rm D}>0$, then $tA_0+\A^*(x)\succ0$ at a maximizer.
If $t=0$, the inequality persists for small $t>0$. Dividing by $t$ gives
a feasible point $x/t$. If $f_{\rm D}<0$, then \eqref{eq:D} is infeasible,
since any feasible $z$ would give
\[
 (t,x):=\frac{(1,z)}{\|(1,z)\|_\infty},\qquad
 tA_0+\A^*(x)=t(A_0+\A^*(z))\succeq0.
\]

\subsubsection*{Approximating $f_{\rm D}$.}
On the faces $x_i=\pm1$ and $t=1$ of $[0,1]\times[-1,1]^m$,
maximize $w\in[-2D,2D]$ subject to
\[
 tA_0+\A^*(x)\succeq wI,\qquad
 D:=4n(m+1)\max\{1,\max_{0\le i\le m,\ j,k}|(A_i)_{jk}|\}.
\]
The bound $\|tA_0+\A^*(x)\|_{\rm op}\le D$ gives the same inner and outer
radii as in Appendix~\ref{sec:tests}. Thus
$|\hat f_{\rm D}-f_{\rm D}|\le\epsilon/2$ costs $\poly(N)$ bit operations.
Use the sign of $\hat f_{\rm D}$ if $|\hat f_{\rm D}|>\epsilon/2$.
Otherwise $|f_{\rm D}|\le\epsilon$ and we decide \eqref{eq:D} exactly.

\subsubsection*{Exact decision.}
For the eigenvalues $\lambda_i$ of $A_0+\A^*(x)$,
\[
 A_0+\A^*(x)\succeq0
 \quad\Longleftrightarrow\quad
 \underbrace{\det(zI+A_0+\A^*(x))}_{\prod_{i=1}^n(z+\lambda_i)}
 \text{ has nonnegative coefficients in }z.
\]
Indeed, $\lambda_i<0$ would give a positive root, impossible for a monic
polynomial with nonnegative coefficients.
This yields $n$ polynomial inequalities of degree at most $n$ in $m$
variables. After clearing denominators, interpolate on
$\{0,\ldots,n\}^{m+1}$. Determinant values and interpolation denominators
have polynomial bit length, so interpolation costs $(2n)^{O(m)}\poly(N)$
bit operations. One-block real quantifier elimination~\cite[Theorem~2.27]{basu}
has the same bound, proving \eqref{eq:exact-time} for \eqref{eq:D}.

\subsubsection*{A small value of $|f_{\rm D}|$.}
In the repeated-squaring construction adapted from~\cite{ramana}, set
$x_0:=t/2$ and take
\begin{equation}\label{eq:squaring}
 tA_0+\A^*(x)=
 \bigoplus_{i=1}^m\begin{pmatrix}t&x_{i-1}\\x_{i-1}&x_i\end{pmatrix}
 \ \oplus\ (-x_m).
\end{equation}
For $t>0$, positive semidefiniteness requires
$x_i/t\ge(x_{i-1}/t)^2$, hence $0\ge x_m/t\ge 2^{-2^m}$.
For $t=0$, the zero leading diagonals force $x_1=\cdots=x_{m-1}=0$
and the last two blocks require $0\le x_m\le0$. This contradicts
$\|(t,x)\|_\infty=1$ in \eqref{eq:fD}. Compactness gives $f_{\rm D}<0$.
At $t=1$ and $x_i=2^{-2^i}$, each two-by-two block in
\eqref{eq:squaring} is positive semidefinite and the scalar block is
$-2^{-2^m}$. Thus $-2^{-2^m}\le f_{\rm D}<0$.
Certifying the sign by absolute error can require exponentially many bits.

\subsection{The probability bound}

For suitable absolute constants $c,C_0>0$ and $m_0$ we claim
\begin{equation}\label{eq:smallD}
 \Pr\{|f_{\rm D}|\le\epsilon\}\le W^{-cm}
 \qquad(m_0\le m<d,\ W\ge n^{C_0},\ A_0\not\succeq0).
\end{equation}
Call $U$ exceptional in this appendix if $|f_{\rm D}|\le\epsilon$.
For such inputs we prove the analogue of Lemma~\ref{lem:contact}. We need \eqref{eq:cross} for every ordered pair
$U,U'$ and, in place of \eqref{eq:contact},
\begin{equation}\label{eq:dual-contact}
 \begin{gathered}
 \|x\|_\infty=\max_jY_{jj}=1,\qquad 0\le t\le R^{1/100},\qquad Y,Z\succeq0,\\
 \|Z-tA_0-\A_U^*(x)\|+\|\A_U(Y)\|+\|ZY\|\le R^{-20T}.
 \end{gathered}
\end{equation}

\subsubsection*{Approximate feasibility and complementarity.}
Let $(t,x)$ maximize \eqref{eq:fD} and set
$Z:=tA_0+\A_U^*(x)+\epsilon I\succeq0$. As in \eqref{eq:primal-minimax},
\begin{equation}\label{eq:dual-minimax}
 \epsilon\ge(f_{\rm D})_+
 =\max_{\substack{0\le s\le1\\\|z\|_\infty\le1}}
   \min_{Y\succeq0,\,\tr Y=1}
     \big(s\langle A_0,Y\rangle+z^\top\A_U(Y)\big)
 =\min_{Y\succeq0,\,\tr Y=1}
     \big(\langle A_0,Y\rangle_++\|\A_U(Y)\|_1\big).
\end{equation}
Choose a minimizer $Y$ in \eqref{eq:dual-minimax}. Primes denote the
choices at $U'$. Since $0\le t'\le1$ and $\|x'\|_\infty\le1$,
\begin{equation}\label{eq:dual-product}
 (x')^\top(\A_U-\A_{U'})(Y)+\underbrace{\langle Z',Y\rangle}_{\ge0}
 =\underbrace{(x')^\top\A_U(Y)+t'\langle A_0,Y\rangle}_{\le\epsilon}
  +\underbrace{\epsilon\tr Y}_{=\epsilon}
 \le2\epsilon .
\end{equation}
Taking $U'=U$ gives $\langle Z,Y\rangle\le2\epsilon$. By \eqref{eq:encoding}
and \eqref{eq:input-norms}, $\|A_0\|\le n2^N$ and
$\|Z\|_{\rm op}\le\sum_{i=0}^m\|A_i\|_{\rm op}+\epsilon\le2^{O(N)}$.
As $\|Y\|_{\rm op}\le\tr Y=1$, \eqref{eq:product} gives
$\|ZY\|^2\le2^{O(N)}\epsilon$.

\subsubsection*{Normalization.}
Divide $Y$ by $\max_jY_{jj}\ge1/n$. To bound the scaling of $(t,x,Z)$,
suppose $\|x\|_\infty<1$. Then \eqref{eq:fD} forces $t=1$.
Choose $1\le q\le2^N$ with $qA_0$ integral. Its characteristic polynomial
shows that the product of its nonzero eigenvalues is a nonzero integer.
Since $\lambda_{\min}(A_0)<0$ and
$A_0+\A_U^*(x)+\epsilon I\succeq0$,
\begin{equation}\label{eq:dual-eigenvalue}
 \|x\|_\infty\sum\nolimits_{i=1}^m\|A_i\|_{\rm op}
 \ge\|\A_U^*(x)\|_{\rm op}\ge -\lambda_{\min}(A_0)-\epsilon
 \ge \tfrac{1}{q\|qA_0\|_{\rm op}^{n-1}}-\epsilon>0 .
\end{equation}
By \eqref{eq:dual-eigenvalue}, \eqref{eq:input-norms} and
$1\le\|qA_0\|_{\rm op}\le n2^{2N}$,
$\|x\|_\infty\ge2^{-O(nN)}>R^{-1/100}$.
Divide $(t,x,Z)$ by $\|x\|_\infty$. By \eqref{eq:dual-minimax},
\eqref{eq:product} and \eqref{eq:dual-product}, the residual in
\eqref{eq:dual-contact} and the left side of \eqref{eq:cross} are
at most $R^2\sqrt\epsilon\le R^{-20T}$ and
$2nR^{1/100}\epsilon\le R^{-10T}$, respectively.

\subsubsection*{Counting.}
Use the same costs \eqref{eq:profile} and choice \eqref{eq:choice} as in
Lemma~\ref{lem:cases}. Case~1 follows from Section~\ref{sec:shift} by
\eqref{eq:cross} and the normalizations in \eqref{eq:dual-contact}.
In Cases~2 and~3, use the two equations from
\eqref{eq:dual-contact} in place of those from \eqref{eq:contact},
\[
 Z\approx tA_0+\A_U^*(x),\qquad \A_U(Y)\approx0 .
\]
Thus in \eqref{eq:zx} and \eqref{eq:ypivotH} use
\[
 Z_*:=tA_0+\A_V^*(x_0)+R^{-A+2}I,\qquad
 S_*:=tA_0+\A_{\widehat U}^*(x).
\]
In \eqref{eq:x-projection} the added term cancels, giving
$\|Z-tA_0-\A_V^*(x_0)\|\le R^{-A+1}$. Also $\|S_*\|_{\rm op}\le R$
by $t\le R^{1/100}$ and \eqref{eq:input-norms}.
Drop $ub$ in \eqref{eq:rowx} and \eqref{eq:y-row-test}. This gives
the following stage parameter counts.
\[
\begin{array}{lccc}
\toprule
 \text{Test} & \eqref{eq:P} & \eqref{eq:D} & \text{Distinguished for \eqref{eq:D}}\\
\midrule
 \text{Section~\ref{sec:xblock}} & H-h_i+e & H-h_i+e+1 & x_0,t\\
 \text{Section~\ref{sec:xrow}} & h_i+e+1 & h_i+e+1 & x_0,t\\
 \text{Section~\ref{sec:y-row}} & e+1 & e & \theta\\
 \text{Section~\ref{sec:y-pivots}} & m+e+J-N_i & m+e+1+J-N_i & \theta\\
\bottomrule
\end{array}
\]
In Case~2, $Z_*$ is affine in $(x_0,t)$, so all determinant degree
bounds in Sections~\ref{sec:xblock} and~\ref{sec:xrow} hold with
$e+1$ distinguished parameters. In Case~3, the extra term in
\eqref{eq:preinv} is $t[D_*^{-1}\mathcal C(A_0)]_p$, linear in $t$
and unchanged when $P_{:,p}$ is resampled with $\theta,t$ fixed.
The random rows, bounds in \eqref{eq:multi-transfer} and counts of
discrete choices are unchanged.

By \eqref{eq:saving} and \eqref{eq:exponents}, adding one parameter at
each stage of a test reduces its exponent by at most
$\sum_i(\alpha_i-\alpha_{i-1})=\alpha_L\le\beta+1=O(e\beta)$,
since $\beta\ge 0.03e\ge 0.03$. Thus the errors in \eqref{eq:xend} and
\eqref{eq:yend} absorb the loss. Summing as in the proof of
Proposition~\ref{prop:smallf} gives \eqref{eq:smallD}.

For $m<m_0$, the exact test takes polynomial time by
\eqref{eq:exact-time}. For $m\ge m_0$, the proof for \eqref{eq:P}
applies with \eqref{eq:smallD} in place of \eqref{eq:smallP},
including the correction in Appendix~\ref{sec:tests} when $N$ is
unknown. This gives both the probability bound and
\eqref{eq:expected-work} for \eqref{eq:D}. Taking the smaller $c$,
the larger $C$ and the sum of the two polynomials gives common
bounds for both problems.

\bibliographystyle{amsplain}

\end{document}